\documentclass[11pt,reqno]{amsart}
\usepackage{amsmath,amssymb,amsthm,mathtools}
\usepackage[margin=1in]{geometry}
\usepackage{booktabs}
\usepackage{hyperref}

\newtheorem{theorem}{Theorem}[section]
\newtheorem{proposition}[theorem]{Proposition}
\newtheorem{lemma}[theorem]{Lemma}
\newtheorem{corollary}[theorem]{Corollary}
\theoremstyle{definition}

\newtheorem{example}[theorem]{Example}
\newtheorem{remark}[theorem]{Remark}
\newtheorem{problem}[theorem]{Problem}
\theoremstyle{plain}
\newtheorem{mainthm}{Theorem}

\newcommand{\bowtiel}{\mathbin{\triangleright\!\!\triangleleft}}
\newcommand{\lt}{\triangleright}
\newcommand{\rt}{\triangleleft}
\newcommand{\ncl}[1]{\langle\!\langle #1\rangle\!\rangle}
\DeclareMathOperator{\Aut}{Aut}
\DeclareMathOperator{\Cov}{Cov}
\DeclareMathOperator{\core}{core}

\title[Relations among coset generators]{Relations among coset generators in Zappa--Sz\'ep products}
\author{F\i rat Ate\c{s}}
\address{Department of Mathematics, Faculty of Science, Bal\i kesir University, 10145 Bal\i kesir, Turkey}
\email{firat@balikesir.edu.tr}

\begin{document}

\begin{abstract}
A family of output maps $\theta$ on the right cosets of a subgroup $H$ of a group $G$, subject to a cocycle rule, defines a Zappa--Sz\'ep product $G\bowtiel F(X)$ with the free group on the cosets, and at the same time a Mealy automaton. We study what happens when relations are imposed among the coset generators, and determine when $G$ survives as a factor and what the other factor becomes. Write $\kappa=\theta_{x_H}$. For the power relations $x^n=1$ the result is $G\bowtiel(C_n*\cdots*C_n)$, with $G$ embedded, if and only if $\kappa(g)\in Hg$ for all $g$ and $\kappa^n=\mathrm{id}$; we count these families and show that, with $G$ embedded, different orders on different states are impossible. For finite $G$ and every family with $\kappa(g)\in Hg$ we determine the group completely: it is $(G/N)\bowtiel(C_n*\cdots*C_n)$ for an explicitly computable normal subgroup $N$, which can be strictly larger than the obvious candidate. The proof writes the group as an amalgamated free product, using its description as an HNN extension, which goes back to Lawson and Wallis. Commutation relations lead to right-angled Artin groups, and a commutation between two states propagates along its orbit. Combining powers, commutators and linear relations, we obtain abelian right factors as quotients of the permutation module $(\mathbb Z/n)[H\backslash G]$; in particular every homocyclic group $(C_n)^k$ with $k\ge2$ occurs, with non-automorphic output maps except for $(C_2)^2$. Without the condition $\kappa(g)\in Hg$ the right factor can be a von Dyck group or a finite non-cyclic group such as $A_4$, $C_5\rtimes C_4$ or $C_7\rtimes C_3$; its finiteness is not determined by the curvature of the underlying triangle of groups in the sense of Gersten and Stallings.
\end{abstract}

\maketitle

%=====================================================================
\section{Introduction}
%=====================================================================

\subsection*{Background and motivation}
A group $M$ is a Zappa--Sz\'ep product of subgroups $A$ and $B$ if every element of $M$ can be written uniquely as $ab$ with $a\in A$, $b\in B$; such exact factorizations go back to Zappa \cite{Z} and Sz\'ep \cite{Sz}, and they are equivalent to matched pairs of groups \cite{Brin}. We recall the definition. Let $A$ and $B$ be groups. A \emph{matched pair} structure on $(A,B)$ consists of two maps
\[
B\times A\to A,\ (b,a)\mapsto b\lt a,\qquad B\times A\to B,\ (b,a)\mapsto b\rt a,
\]
such that for all $a,a'\in A$ and $b,b'\in B$
\begin{align*}
(bb')\lt a&=b\lt(b'\lt a), & (bb')\rt a&=\bigl(b\rt(b'\lt a)\bigr)(b'\rt a),\\
b\lt(aa')&=(b\lt a)\bigl((b\rt a)\lt a'\bigr), & (b\rt a)\rt a'&=b\rt(aa'),
\end{align*}
and $1\lt a=a$, $b\lt 1=1$, $1\rt a=1$, $b\rt 1=b$. Thus $B$ acts on the set $A$ from the left and $A$ acts on the set $B$ from the right, and each action is twisted by the other. The set $A\times B$ with the multiplication
\[
(a,b)(a',b')=\bigl(a\,(b\lt a'),\ (b\rt a')\,b'\bigr)
\]
is then a group, the (external) \emph{Zappa--Sz\'ep product} $A\bowtiel B$. The maps $a\mapsto(a,1)$ and $b\mapsto(1,b)$ embed $A$ and $B$ as subgroups that intersect trivially, every element can be written uniquely as $ab$ with $a\in A$, $b\in B$, and the actions are recovered from the commutation rule
\[
b\,a=(b\lt a)(b\rt a)\qquad(a\in A,\ b\in B).
\]
Conversely, if a group $M$ has subgroups $A$ and $B$ with $M=AB$ and $A\cap B=1$, then writing $ba$ in the form $a'b'$ defines a matched pair structure on $(A,B)$, and $M\cong A\bowtiel B$ \cite{Brin}. If $b\rt a=b$ for all $a,b$, then $B$ acts on $A$ by automorphisms and $A\bowtiel B$ is the semidirect product $A\rtimes B$; if moreover $b\lt a=a$, it is the direct product. In terms of presentations: if $A=\langle Y\mid \mathcal S\rangle$ and $B=\langle Z\mid \mathcal T\rangle$, then $A\bowtiel B$ has the presentation $\langle Y,Z\mid \mathcal S,\,\mathcal T,\,z\,y=(z\lt y)(z\rt y)\ (y\in Y,\ z\in Z)\rangle$, where $z\lt y$ and $z\rt y$ are written as words in $Y$ and in $Z$, respectively \cite{Brin}.

Let $G$ be a group, $H\le G$, and let $H\backslash G=\{Ha: a\in G\}$ be the set of right cosets of $H$ in $G$. We take one symbol $x_{Ha}$ for each right coset and put $X=\{x_{Ha}: Ha\in H\backslash G\}$. Here $a$ ranges over all of $G$, and $x_{Ha}=x_{Hb}$ if and only if $Ha=Hb$, so $|X|=[G:H]$; for example, $X=\{x_H\}$ when $H=G$, and $X=\{x_{\{g\}}: g\in G\}$ when $H=1$. In \cite{A} it was shown that a family of bijections $\theta_{x_{Ha}}\colon G\to G$ satisfying the cocycle rule
\begin{equation}\label{eq:cocycle}
\theta_{x_{Ha}}(g_1g_2)=\theta_{x_{Ha}}(g_1)\,\theta_{x_{Hag_1}}(g_2)\qquad(a,g_1,g_2\in G)
\end{equation}
turns the relative presentation
\begin{equation}\label{eq:P}
\mathcal P=\bigl\langle X,G \bigm| x_{Ha}\,g=\theta_{x_{Ha}}(g)\,x_{Hag}\ \ (a,g\in G)\bigr\rangle
\end{equation}
into a presentation of a Zappa--Sz\'ep product, and at the same time defines a Mealy automaton.

The product $G\bowtiel F(X)$ of \cite{A} is a Zappa--Sz\'ep product in the above sense, with left factor $A=G$ and right factor $B=F(X)$: the generators $x_{Ha}$ act on $G$ through the maps $\theta_{x_{Ha}}$, $x_{Ha}\lt g=\theta_{x_{Ha}}(g)$, and $G$ acts on $X$ by permuting the cosets, $x_{Ha}\rt g=x_{Hag}$. A family $\theta=(\theta_x)_{x\in X}$ of maps $G\to G$ is called \emph{admissible} if it satisfies the cocycle rule~\eqref{eq:cocycle}; we always assume that the maps $\theta_x$ are bijections. For such a family, the group $M$ defined by the presentation~\eqref{eq:P} is isomorphic to $G\bowtiel F(X)$ \cite[Theorem~2.8]{A}. In particular $G$ and $F(X)$ embed in $M$, and every element of $M$ has a unique normal form $g\,w$ with $g\in G$ and $w\in F(X)$.

We use the notation of \cite{A}. On $X^{-1}$ the actions are given by $\theta_{x_{Ha}^{-1}}=\theta_{x_{Ha}}^{-1}$ and
\begin{equation}\label{eq:inv}
x_{Ha}^{-1}\rt g=\bigl(x_{Ha}\rt\theta_{x_{Ha}}^{-1}(g)\bigr)^{-1}.
\end{equation}
For a word $w=z_1\cdots z_k$ over $X\cup X^{-1}$, $w\lt g=\theta_{z_1}\cdots\theta_{z_k}(g)$, and
\begin{equation}\label{eq:wordaction}
w\rt g=(z_1\rt g_1)(z_2\rt g_2)\cdots(z_k\rt g_k),\qquad g_k=g,\ g_{i}=\theta_{z_{i+1}\cdots z_k}(g).
\end{equation}
By \cite[Theorem~2.8]{A} these maps are well defined on $F(X)$ and satisfy the matched-pair axioms; in particular, for $u,v\in F(X)$ and $g,g_1,g_2\in G$,
\begin{align}
(uv)\lt g&=u\lt(v\lt g), & (uv)\rt g&=\bigl(u\rt(v\lt g)\bigr)(v\rt g),\label{eq:ax1}\\
u\lt(g_1g_2)&=(u\lt g_1)\bigl((u\rt g_1)\lt g_2\bigr), & (u\rt g_1)\rt g_2&=u\rt(g_1g_2),\label{eq:ax2}
\end{align}
and $1\rt g=1$, $u\lt 1=1$. For $w\in F(X)$ we write $\theta_w(g)=w\lt g$. By the first identity in \eqref{eq:ax1}, $\theta_{uv}=\theta_u\circ\theta_v$; thus $w\mapsto\theta_w$ is a homomorphism from $F(X)$ to the group $\mathrm{Sym}(G)$ of all bijections of $G$, that is, a left action of $F(X)$ on the set $G$. This should not be confused with the individual maps $\theta_w\colon G\to G$, which are in general not homomorphisms of $G$: by the first identity in \eqref{eq:ax2} they satisfy the cocycle rule $\theta_u(g_1g_2)=\theta_u(g_1)\,\theta_{u\rt g_1}(g_2)$. Applying \eqref{eq:ax1} to $uu^{-1}=1$ gives
\begin{equation}\label{eq:uuinv}
\bigl(u\rt(u^{-1}\lt g)\bigr)\,(u^{-1}\rt g)=1\qquad(u\in F(X),\ g\in G).
\end{equation}
Finally, by \cite[Lemma~2.7]{A}, in $M$ we have
\begin{equation}\label{eq:Lemma27}
w\,g=(w\lt g)(w\rt g)\qquad(w\in F(X),\ g\in G).
\end{equation}

By \cite[Theorem~2.11]{A}, with $\kappa:=\theta_{x_H}$ and $\rho:=\kappa|_H$,
\begin{equation}\label{eq:kappa}
\kappa(hg)=\rho(h)\kappa(g)\ \ (h\in H,\ g\in G),\qquad \theta_{x_{Ha}}(g)=\kappa(a)^{-1}\kappa(ag),
\end{equation}
and conversely every $\kappa$ with the first property defines an admissible family by the second formula; all $\theta_{x_{Ha}}$ are bijective if and only if $\kappa$ is.

The same data define a Mealy automaton $\mathcal A$ \cite{N} with state set $X$ and alphabet $G$. In the state $x$ it reads a letter $g$, writes the letter $\theta_x(g)$ and moves to the state $x\rt g$; we write this transition as $x\xrightarrow{\,g\mid\theta_x(g)\,}x\rt g$. By~\eqref{eq:Lemma27}, the run of $\mathcal A$ on a word $g_1\cdots g_k$ starting in $x$ computes the normal form of $x\,g_1\cdots g_k$ in $M$ \cite[Proposition~3.1]{A}. A \emph{covering automorphism} of $\mathcal A$ is a permutation of $X$ that preserves all labelled transitions, and these permutations form the \emph{covering group} $\Cov(\mathcal A)$. By \cite[Theorem~3.10]{A},
\[
\Cov(\mathcal A)\cong N_\kappa/H,\qquad N_\kappa=\{v\in N_G(H):\ \kappa(va)=\kappa(v)\kappa(a)\ \text{for all } a\in G\}.
\]

In this construction the right factor is always the free group $F(X)$. This raises two natural questions: which other groups can occur as right factors, and what happens to the product when relations are imposed among the states? We first study, and in most detail, the power relations $x^n=1$ ($x\in X$), which require every state of the automaton to have order dividing $n$. Adding them can have two effects: either $G$ survives and only the right factor changes, or the relations propagate through the cocycle rule into $G$ and part of $G$ collapses. The main results of this paper give a complete answer to the question of which of these happens, and of what the resulting group is, for all families satisfying a natural condition on $\kappa$ (for the second question, when $G$ is finite). We then impose commutation relations among the states and, combining them with power relations and linear relations, obtain finite abelian right factors.

\subsection*{Main results}
Let $M_n$ be the group defined by $\mathcal P$ in \eqref{eq:P} together with the relations $x^n=1$ for all $x\in X$.

\begin{mainthm}[Theorem~\ref{thm:main}]\label{thmA}
Let $n\ge2$. The natural map $G\to M_n$ is injective and, via the natural maps, $M_n\cong G\bowtiel(C_n*\cdots*C_n)$, if and only if
\[
\kappa(g)\in Hg\ \ \text{for all } g\in G\qquad\text{and}\qquad \kappa^n=\mathrm{id}.
\]
\end{mainthm}
Here $C_n*\cdots*C_n=F(X)/\langle\!\langle x^n\ (x\in X)\rangle\!\rangle$ is the quotient of the right factor $F(X)$ by the new relations; it has one free factor $C_n=\langle x_{Ha}\rangle$ for each coset $Ha$. Thus Theorem~\ref{thmA} says that adding $x^n=1$ to $\mathcal P$ in \eqref{eq:P} only replaces $F(X)$ by this quotient, and leaves $G$ unchanged, exactly when the two conditions hold.

These families can be counted. If $G$ is finite, their number is
\[
\sum_{\substack{\rho\in\Aut(H)\\ \rho^n=\mathrm{id}}}\bigl|\{c\in H:\rho^{n-1}(c)\cdots\rho(c)\,c=1\}\bigr|^{\,[G:H]-1}
\]
(Theorem~\ref{thm:count}). Among them, exactly those with $\kappa=\psi\in\Aut(G)$, $\psi(g)\in Hg$ for all $g$ and $\psi^n=\mathrm{id}$ are constant (automorphic) families; in all the others no output map is a homomorphism. So Theorem~\ref{thmA} is not restricted to automorphic output maps.

Prescribing different orders on different states gives nothing new of this kind: with $G$ embedded, the product is never of the form $G\bowtiel(C_{n_1}*\cdots*C_{n_m})$ with $n_1,\dots,n_m$ not all equal, and in the coset-preserving case the orders collapse to their greatest common divisor (Theorem~\ref{thm:variable}, Proposition~\ref{prop:gcd}).

The condition $\kappa(g)\in Hg$ says that the output letter of every transition leads to the same state as the input letter. For all families with this property on a finite group $G$ we determine $M_n$ completely, whether or not $\kappa^n=\mathrm{id}$.

\begin{mainthm}[Theorem~\ref{thm:cp}]\label{thmB}
Let $G$ be finite and $\kappa(g)\in Hg$ for all $g$; write $\kappa(t)=c_t\,t$ for $t$ in a transversal $T$. Let $N$ be the smallest normal subgroup of $G$ that contains the elements $\rho^n(h)h^{-1}$ $(h\in H)$ and $\rho^{n-1}(c_t)\cdots\rho(c_t)c_t$ $(t\in T)$ and satisfies $\rho(N\cap H)\subseteq N$. Then the kernel of $G\to M_n$ is $N$, and
\[
M_n\cong (G/N)\bowtiel(C_n*\cdots*C_n)\qquad\bigl([G:HN]\ \text{free factors}\bigr).
\]
\end{mainthm}
Note the condition $\rho(N\cap H)\subseteq N$ in Theorem~\ref{thmB}. It is needed because $y\,h\,y^{-1}=\rho(h)$ in $M_n$, where $y=x_H$ (Proposition~\ref{prop:hnn}): if an element $h\in H$ becomes trivial, then so does $\rho(h)$. It cannot be omitted: for a family on $(S_4,D_4)$ with $n=4$, the normal closure of the elements $\rho^n(h)h^{-1}$ and $\rho^{n-1}(c_t)\cdots\rho(c_t)c_t$ is the Klein four-group, but $N=S_4$ and $M_4\cong C_4$ (Example~\ref{ex:NneL}).

The proof rests on the description of $G\bowtiel F(X)$ as the HNN extension of $G$ along $\rho$ (Proposition~\ref{prop:hnn}), which in a different language goes back to Lawson and Wallis \cite{LW,W}. Under the condition $\kappa(g)\in Hg$ all relations involving the stable letter lie in the subgroup generated by $H$ and the stable letter, so $M_n$ becomes an amalgamated free product of $G/N$ and the finite group $\bigl(H/(N\cap H)\bigr)\rtimes C_n$ over $H/(N\cap H)$. Since both factors embed in an amalgamated free product, the kernel of $G\to M_n$ is exactly $N$.

Commutation relations among the states lead to right-angled Artin groups.

\begin{mainthm}[Theorem~\ref{thm:comm}]\label{thmC}
Let $E$ be a set of pairs of distinct states and add the relations $[x,y]=1$ for $\{x,y\}\in E$. Then $G$ embeds, meets the image of $F(X)$ trivially, and the group is $G\bowtiel A(\Gamma)$, where $A(\Gamma)$ is the right-angled Artin group on the graph $\Gamma$ formed by the $G$-orbit of $E$, if and only if for every $\{x_{Ha},x_{Hb}\}\in E$ the output maps commute and $\theta_{x_{Hb}}(u)u^{-1}\in a^{-1}Ha$, $\theta_{x_{Ha}}(u)u^{-1}\in b^{-1}Hb$ for all $u$.
\end{mainthm}

A single commutation relation thus propagates along its orbit. If all commutators are added, the right factor becomes abelian: if $H$ is normal, $\kappa(g)\in Hg$, the outputs commute pairwise and $\kappa^n=\mathrm{id}$, then all commutators together with $x^n=1$ give $G\bowtiel(C_n)^{[G:H]}$, a finite group when $G$ is finite (Corollary~\ref{cor:abelian}). For instance, the family of \cite[Example~2.15]{A} on $\mathbb Z_6$ gives $\mathbb Z_6\bowtiel(C_2)^3$, a group of order $48$ with non-automorphic output maps (Example~\ref{ex:Z6comm}).

Finally, combining powers, commutators and linear relations among the states, we obtain prescribed finite abelian right factors. Let $C=\core_G(H)=\bigcap_{g\in G}g^{-1}Hg$ be the largest normal subgroup of $G$ contained in $H$. Let $(\mathbb Z/n)^X$ be the group of vectors $e=(e_x)_{x\in X}$ with entries in $\mathbb Z/n$, one for each state, on which $G$ acts by permuting the coordinates as it permutes the states; for $e\in(\mathbb Z/n)^X$ let $r_e=\prod_x x^{e_x}$, the word whose image in $(\mathbb Z/n)^X$ is $e$. The notation is explained in detail in Subsection~\ref{subsec:abelian}.

\begin{mainthm}[Theorem~\ref{thm:abelian}]\label{thmD}
Suppose that $\theta_x(u)u^{-1}\in C$ for all $x\in X$ and $u\in G$, that the output maps commute pairwise, and that $\theta_x^n=\mathrm{id}$ for all $x$. Let $V\le(\mathbb Z/n)^X$ be a subgroup with $\prod_x\theta_x^{e_x}=\mathrm{id}$ for all $e\in V$, and let $\bar V$ be the $G$-submodule it generates in the permutation module $(\mathbb Z/n)^X=(\mathbb Z/n)[H\backslash G]$. Adding all commutators, all relations $x^n=1$ and the relations $r_e=1$ $(e\in V)$ gives
\[
G\bowtiel\bigl((\mathbb Z/n)^X/\bar V\bigr),
\]
with $G$ embedded.
\end{mainthm}

Thus every finite abelian right factor of this kind is a quotient of the permutation module. Conversely, every homocyclic group of rank at least $2$ arises: for all $n,k\ge2$ there are families on $\mathbb Z_{nk}$ giving $\mathbb Z_{nk}\bowtiel(C_n)^k$, with non-automorphic output maps unless $(n,k)=(2,2)$ (Proposition~\ref{prop:homocyclic}). In particular every elementary abelian group $(C_p)^k$, $k\ge2$, is the right factor of such a product.

The hypotheses of Theorem~\ref{thmD} hold for many families with $H$ not normal, for instance for $93$ non-trivial families on $(S_4,D_4)$ (Remark~\ref{rem:commdata}).

\subsection*{Beyond the coset condition}
The condition $\kappa(g)\in Hg$ in Theorems~\ref{thmA}, \ref{thmB} and~\ref{thmD} is what makes a complete answer possible: under it, all relations involving the stable letter $y$ lie in the subgroup generated by $H$ and $y$. Without this condition the right factor need not be a free product of cyclic groups, and we obtain the following partial results. If every $\theta_x^n$ is the identity, $G$ still embeds and $M_n\cong G\bowtiel K_n$ (Theorem~\ref{thm:trivialaction} and Corollary~\ref{cor:Kn}). Here the right factor $K_n$ is the quotient of $F(X)$ by the words $x^n\rt g$ $(x\in X,\ g\in G)$: since the relation $x^n=1$ is propagated by the action of $G$, all these words become trivial. They are positive words of length $n$ in the states, so $K_n$ has an explicit presentation; it is a quotient of $C_n*\cdots*C_n$, and equal to it exactly in the coset-preserving case. For $n=2$ the factor is always a free product of copies of $C_2$ (Proposition~\ref{prop:n2}); for $n\ge3$ it can be a free product of von Dyck groups of type $(4,4,2)$ (Example~\ref{ex:triangle}) or a finite non-cyclic group, for instance
\[
\mathbb Z_3^2\bowtiel(C_3\times C_3),\qquad\text{a group of order } 81
\]
(Example~\ref{ex:finiteK}; further examples with $K_n\cong A_4$, $C_5\rtimes C_4$ or $C_3\times(C_7\rtimes C_6)$ are listed in Table~\ref{tab:finiteK}). Thus the construction produces finite Zappa--Sz\'ep products with non-trivial right factors. For every family, $M_n$ is a split extension of $C_n$ by a quotient of the colimit of a cycle of $n$ copies of $G$ (Proposition~\ref{prop:polygon}); for $n=3$ this colimit is a triangle of groups in the sense of Gersten and Stallings \cite{St}. Its curvature does not decide the finiteness of $K_n$: for a constant family on $D_7$ the triangle is hyperbolic, with all angles equal to $\pi/7$, and its colimit is infinite, but the remaining relations make $K_3\cong C_7\rtimes C_3$ finite, and $M_3\cong D_7\bowtiel(C_7\rtimes C_3)\cong(C_7\times C_7)\rtimes C_6$ (Example~\ref{ex:D14}). If some $\theta_x^n$ is not the identity, Proposition~\ref{prop:index} describes the part of $G$ that falls into the right factor; $G$ may then collapse, or embed while meeting the right factor (Example~\ref{ex:Z8n2}).

Along the way we prove a descent criterion for arbitrary relators (Proposition~\ref{prop:descent}) and compute the abelianization of $M_n$ (Proposition~\ref{prop:ab}), which serves as an isomorphism invariant for distinguishing the groups obtained.

\subsection*{Organization}
Section~\ref{sec:hnn} gives the HNN presentation. Section~\ref{sec:descent} contains the descent criterion. Section~\ref{sec:power} proves Theorem~\ref{thmA}, with examples and the abelianization. Section~\ref{sec:collapse} treats relators acting trivially on $G$, the finiteness of the right factor, and the general case, where Theorem~\ref{thmB} is proved. Section~\ref{sec:comm} treats commutation relations and proves Theorems~\ref{thmC} and~\ref{thmD}. Section~\ref{sec:further} collects open problems. Some statements were checked, and the examples found, by computer (exhaustive enumeration of families on small groups and Todd--Coxeter coset enumeration); all proofs are independent of these computations.

%=====================================================================
\section{The HNN presentation}\label{sec:hnn}
%=====================================================================

Recall that, for $n\ge2$, $M_n$ denotes the group defined by $\mathcal P$ in \eqref{eq:P} together with the relations $x^n=1$ for all $x\in X$; thus $M_n$ is the quotient of $M$ by the normal closure of the elements $x^n$, $x\in X$. Our first question is how $M_n$ is related to $G$ and to $C_n*\cdots*C_n=F(X)/\langle\!\langle x^n\ (x\in X)\rangle\!\rangle$.

The following proposition is, in the present notation, a special case of a theorem of Lawson and Wallis \cite{LW}: the universal group of an irreducible Rees monoid is an HNN extension of its group of units with a single stable letter, and every such HNN extension arises in this way. In \cite[Ch.~2]{W} it is shown moreover that for symmetric Rees monoids this HNN extension is a Zappa--Sz\'ep product of a free group and a group. The Zappa--Sz\'ep products of \cite{A} are closely related to transitive self-similar actions (see the introduction of \cite{A}), and the proposition can be read as the group-theoretic form of this description. For constant families, $\theta_x=\varphi$ for all $x$ with $\varphi\in\Aut(G)$, the proposition was observed by Ate\c{s}, Logan and Pride: an HNN extension $\langle G,t\mid t^{-1}ht=\varphi(h)\ (h\in H)\rangle$ whose associated isomorphism is the restriction of an automorphism of $G$ is the Zappa--Sz\'ep product of $G$ and the free group on the cosets of $H$ \cite[Proposition~4.1.1]{LoT}. In general $\rho$ need not extend to an automorphism of $G$, and the output maps need not be homomorphisms. We include a direct proof, which does not rely on \cite{LW}, because we need the explicit stable letter $x_H$, the associated subgroups $H$ and $\rho(H)$, and the formula for the remaining generators.

\begin{proposition}[HNN presentation; cf.\ \cite{LW,W,LoT}]\label{prop:hnn}
Let $\theta$ be an admissible family of bijections, $\kappa=\theta_{x_H}$ and $\rho=\kappa|_H$. Then $g\mapsto g$, $y\mapsto x_H$ induces an isomorphism
\[
\bigl\langle G,\,y\bigm| y\,h\,y^{-1}=\rho(h)\ \ (h\in H)\bigr\rangle\ \xrightarrow{\ \cong\ }\ M,
\]
whose inverse sends $x_{Hg}$ to $\kappa(g)^{-1}y\,g$. Thus $M$ is the HNN extension of $G$ with associated subgroups $H$ and $\rho(H)$ (note that $\rho$ is injective, since $\kappa$ is bijective), and its isomorphism type depends only on $(G,H,\rho)$, not on the values $\kappa(t)$ of $\kappa$ on a transversal. In particular, for the power relations,
\begin{equation}\label{eq:hnnpower}
M_n\cong\bigl\langle G,\,y\bigm| y\,h\,y^{-1}=\rho(h)\ (h\in H),\ \ \bigl(t\kappa(t)^{-1}y\bigr)^n=1\ (t\in T)\bigr\rangle ,
\end{equation}
where $T$ is a right transversal of $H$.
\end{proposition}

\begin{proof}
Fix a right transversal $T$ of $H$ with $1\in T$, and write $y=x_H$. Every state is $x_{Ht}$ for exactly one $t\in T$.

\emph{Elimination of the states $x_{Ht}$, $t\ne1$.} The relation of \eqref{eq:P} with $a=1$ and $g=t\in T$ reads $x_H\,t=\theta_{x_H}(t)\,x_{Ht}=\kappa(t)\,x_{Ht}$, that is,
\begin{equation}\label{eq:elim}
x_{Ht}=\kappa(t)^{-1}\,y\,t\qquad(t\in T).
\end{equation}
For $t=1$ this is $x_H=y$, since $\kappa(1)=1$. By a Tietze transformation we may use \eqref{eq:elim} to remove the generators $x_{Ht}$, $t\ne1$; then $M$ is generated by $G$ and $y$, and the relations of \eqref{eq:P} have to be rewritten in terms of $G$ and $y$.

\emph{Rewriting the relations.} Let $a,g\in G$. Write $a=h_1t_1$ and $t_1g=h\,t_2$ with $h_1,h\in H$ and $t_1,t_2\in T$. Then $x_{Ha}=x_{Ht_1}$ and $x_{Hag}=x_{Ht_1g}=x_{Ht_2}$, and $\theta_{x_{Ha}}=\theta_{x_{Ht_1}}$. By \eqref{eq:kappa},
\[
\theta_{x_{Ht_1}}(g)=\kappa(t_1)^{-1}\kappa(t_1g)=\kappa(t_1)^{-1}\kappa(ht_2)=\kappa(t_1)^{-1}\rho(h)\,\kappa(t_2).
\]
Substituting \eqref{eq:elim}, the relation $x_{Ha}\,g=\theta_{x_{Ha}}(g)\,x_{Hag}$ becomes
\[
\kappa(t_1)^{-1}y\,t_1g=\kappa(t_1)^{-1}\rho(h)\,\kappa(t_2)\cdot\kappa(t_2)^{-1}y\,t_2=\kappa(t_1)^{-1}\rho(h)\,y\,t_2 .
\]
Since $t_1g=ht_2$, the left-hand side is $\kappa(t_1)^{-1}y\,h\,t_2$. Cancelling $\kappa(t_1)^{-1}$ on the left and $t_2$ on the right, the relation is equivalent to
\[
y\,h\,y^{-1}=\rho(h).
\]
Conversely, every $h\in H$ occurs in this way: take $a=1$ and $g=h$, so that $t_1=t_2=1$. Hence, after the elimination, the relations of \eqref{eq:P} are equivalent to the relations $yhy^{-1}=\rho(h)$, $h\in H$, and $M\cong\langle G,y\mid yhy^{-1}=\rho(h)\ (h\in H)\rangle$. The isomorphism sends $y$ to $x_H$, and its inverse sends $x_{Hg}$ to $\kappa(g)^{-1}y\,g$: for $g=ht$ this is $\kappa(ht)^{-1}y\,ht=\kappa(t)^{-1}\rho(h)^{-1}\,y\,h\,t=\kappa(t)^{-1}y\,t$, in accordance with \eqref{eq:elim}. The presentation obtained involves only $G$, $H$ and $\rho$, which proves the statement about the isomorphism type.

\emph{The power relations.} By \eqref{eq:elim}, writing $k=\kappa(t)$,
\[
x_{Ht}^n=(k^{-1}y\,t)^n=k^{-1}\bigl(y\,t\,k^{-1}\bigr)^{n}k ,
\]
because the factors $k\,k^{-1}$ between consecutive copies cancel. Put $d=t\kappa(t)^{-1}$. Then $x_{Ht}^n=1$ is equivalent to $(y\,d)^n=1$, and since $(y\,d)^n=y\,(d\,y)^n\,y^{-1}$, this is equivalent to $(d\,y)^n=1$, that is, to $(t\kappa(t)^{-1}y)^n=1$. Finally $x_{Hht}=x_{Ht}$ for $h\in H$, so the relations $x^n=1$, $x\in X$, are exactly the relations $x_{Ht}^n=1$, $t\in T$. This gives \eqref{eq:hnnpower}.
\end{proof}

\begin{remark}
Proposition~\ref{prop:hnn} separates the two kinds of data. The group $M$ only sees the virtual endomorphism $\rho$; the transversal data $\kappa(t)$ determine the Zappa--Sz\'ep decomposition $M=G\,F(X)$ and the automaton, and they reappear in $M_n$ through the elements $t\kappa(t)^{-1}$. In the coset-preserving case $\kappa(t)=c_t\,t$ with $c_t\in H$, and the relators in \eqref{eq:hnnpower} become $(c_t^{-1}y)^n$, which lie in the subgroup generated by $H$ and $y$; this is the key to Theorem~\ref{thm:cp} below.
\end{remark}

%=====================================================================
\section{Quotients of the free factor}\label{sec:descent}
%=====================================================================

Let $R\subseteq F(X)$, let $N=\ncl{R}$ be its normal closure in $F(X)$ and $K=F(X)/N$. Let $M_R$ be the group defined by $\mathcal P$ in \eqref{eq:P} together with the relators $R$; thus $M_R=M/\ncl{R}_M$. That a quotient of a matched pair by a compatible normal subgroup is again a matched pair, and that the corresponding morphism of matched pairs induces a homomorphism of Zappa--Sz\'ep products, is standard; see \cite{ACIM}. The point of Proposition~\ref{prop:descent} is that compatibility can be checked on the relators alone, and that it is equivalent to uniqueness of normal forms in $M_R$.

\begin{lemma}\label{lem:relators}
Suppose that $r\lt g=g$ and $r\rt g\in N$ for all $r\in R$ and $g\in G$. Then $w\lt g=g$ and $w\rt g\in N$ for all $w\in N$ and $g\in G$.
\end{lemma}

\begin{proof}
Let $S$ be the set of all $w\in F(X)$ such that $w\lt g=g$ and $w\rt g\in N$ for every $g\in G$. By hypothesis $R\subseteq S$. We show that $S$ is a normal subgroup of $F(X)$; then $S$ contains the normal closure $N$ of $R$, which is the claim.

\emph{$S$ is a subgroup.} Clearly $1\in S$, since $1\lt g=g$ and $1\rt g=1$. Let $u,v\in S$ and $g\in G$. By \eqref{eq:ax1},
\[
(uv)\lt g=u\lt(v\lt g)=u\lt g=g,\qquad (uv)\rt g=\bigl(u\rt(v\lt g)\bigr)(v\rt g)=(u\rt g)(v\rt g)\in N,
\]
so $uv\in S$. Since $u\lt g=g$ for all $g$, the map $g\mapsto u\lt g$ is the identity of $G$, and so is its inverse $g\mapsto u^{-1}\lt g$. Now \eqref{eq:uuinv} with $u^{-1}\lt g=g$ reads $(u\rt g)(u^{-1}\rt g)=1$, so $u^{-1}\rt g=(u\rt g)^{-1}\in N$. Hence $u^{-1}\in S$.

\emph{$S$ is normal.} Let $u\in S$, $w\in F(X)$ and $g\in G$, and put $g'=w^{-1}\lt g$. First,
\[
(wuw^{-1})\lt g=w\lt\bigl(u\lt(w^{-1}\lt g)\bigr)=w\lt(u\lt g')=w\lt g'=w\lt(w^{-1}\lt g)=g .
\]
Next, $(uw^{-1})\lt g=u\lt g'=g'$, so \eqref{eq:ax1}, applied to $w\cdot(uw^{-1})$ and then to $u\cdot w^{-1}$, gives
\[
(wuw^{-1})\rt g=\bigl(w\rt g'\bigr)\bigl((uw^{-1})\rt g\bigr)=\bigl(w\rt g'\bigr)\bigl(u\rt g'\bigr)\bigl(w^{-1}\rt g\bigr).
\]
By \eqref{eq:uuinv} applied to $w$, $(w\rt g')(w^{-1}\rt g)=1$, that is, $w^{-1}\rt g=(w\rt g')^{-1}$. Therefore
\[
(wuw^{-1})\rt g=(w\rt g')\,(u\rt g')\,(w\rt g')^{-1},
\]
which lies in $N$, because $u\rt g'\in N$ and $N$ is normal in $F(X)$. Hence $wuw^{-1}\in S$.
\end{proof}

\begin{proposition}[Descent criterion]\label{prop:descent}
With the notation above, the following are equivalent.
\begin{enumerate}
\item[(i)] $r\lt g=g$ and $r\rt g\in N$ for all $r\in R$ and $g\in G$.
\item[(ii)] $w\lt g=g$ and $w\rt g\in N$ for all $w\in N$ and $g\in G$.
\item[(iii)] The formulas $(wN)\lt g:=w\lt g$ and $(wN)\rt g:=(w\rt g)N$ give well-defined maps $K\times G\to G$ and $K\times G\to K$.
\item[(iv)] The map $G\times K\to M_R$, $(g,wN)\mapsto g\,w$, is a bijection; that is, every element of $M_R$ has a unique normal form $g\,w$ with $g\in G$, $w\in K$.
\end{enumerate}
If these conditions hold, the maps in (iii) satisfy the matched-pair axioms, and $M_R\cong G\bowtiel K$. In particular $G$ and $K$ embed in $M_R$.
\end{proposition}

\begin{proof}
(i)$\Rightarrow$(ii) is Lemma~\ref{lem:relators}.

(ii)$\Rightarrow$(iii). Every element of the coset $wN$ has the form $wn$ with $n\in N$. By \eqref{eq:ax1} and (ii),
\[
(wn)\lt g=w\lt(n\lt g)=w\lt g,\qquad (wn)\rt g=\bigl(w\rt(n\lt g)\bigr)(n\rt g)=(w\rt g)(n\rt g)\in(w\rt g)N .
\]
So $w\lt g$ and $(w\rt g)N$ depend only on $wN$, and the maps in (iii) are well defined.

(iii)$\Rightarrow$(ii). Let $n\in N$. Then $nN=1N$, so by (iii) $n\lt g=1\lt g=g$ and $(n\rt g)N=(1\rt g)N=N$, that is, $n\rt g\in N$.

(ii) and (iii) $\Rightarrow$ (iv), and the final statement. Each matched-pair axiom for $(G,K)$ is the image of the corresponding axiom for $(G,F(X))$ under the projection $F(X)\to K$, since the maps in (iii) are induced from those on $F(X)$. Hence the external product $Z=G\bowtiel K$ is a group. The map $G\bowtiel F(X)\to Z$, $(g,w)\mapsto(g,wN)$, is a homomorphism: by the multiplication rule of Zappa--Sz\'ep products both $(g,w)(h,v)$ and $(g,wN)(h,vN)$ have first component $g\,(w\lt h)$, and their second components are $(w\rt h)\,v$ and $(w\rt h)N\,vN$. Composing it with the isomorphism $M\cong G\bowtiel F(X)$ of \cite[Theorem~2.8]{A} gives a homomorphism $M\to Z$. It sends every $r\in R$ to $(1,rN)=(1,N)$, the identity of $Z$; hence it factors through a homomorphism $\varphi\colon M_R\to Z$, with $\varphi(g)=(g,N)$ and $\varphi(x)=(1,xN)$.

Conversely, define $\psi\colon Z\to M_R$ by $\psi(g,wN)=gw$. This is well defined, because the elements of $N$ are products of conjugates of relators in $R$, which are trivial in $M_R$. It is a homomorphism: for $(g,u),(h,v)$ with $u,v$ standing for cosets, \eqref{eq:Lemma27} gives $u\,h=(u\lt h)(u\rt h)$ in $M$, hence in $M_R$, and so
\[
\psi\bigl((g,u)(h,v)\bigr)=g\,(u\lt h)(u\rt h)\,v=g\,u\,h\,v=\psi(g,u)\,\psi(h,v).
\]
On generators, $\psi\varphi(g)=\psi(g,N)=g$ and $\psi\varphi(x)=\psi(1,xN)=x$; and $\varphi\psi(g,wN)=\varphi(g)\varphi(w)=(g,N)(1,wN)=(g,wN)$. Hence $\varphi$ and $\psi$ are mutually inverse isomorphisms, and $M_R\cong G\bowtiel K$. Since the elements of $Z$ are the pairs $(g,wN)$, each exactly once, the map $G\times K\to M_R$ in (iv), which is $\psi$, is a bijection. In particular $g\mapsto\psi(g,N)$ and $wN\mapsto\psi(1,wN)$ are injective, so $G$ and $K$ embed in $M_R$.

(iv)$\Rightarrow$(i). Let $r\in R$ and $g\in G$. In $M_R$ we have $r=1$, so \eqref{eq:Lemma27} gives
\[
g=r\,g=(r\lt g)\,(r\rt g).
\]
The left-hand side is the image of the pair $(g,N)$ under the map of (iv), and the right-hand side is the image of $\bigl(r\lt g,\,(r\rt g)N\bigr)$. Since the map is injective, these pairs are equal: $r\lt g=g$ and $(r\rt g)N=N$, that is, $r\rt g\in N$.
\end{proof}

\begin{remark}[Rewriting viewpoint]\label{rem:rewriting}
In the language of rewriting systems \cite{BO}, the critical pairs $x\,x^{-1}g$ and $x^{-1}x\,g$ of $\mathcal P$ in \eqref{eq:P} resolve because of \eqref{eq:inv} and \cite[Lemma~2.1]{A}, while a relator $r$ creates the critical pairs $r\,g\to g$ and $r\,g\to(r\lt g)(r\rt g)$. Condition~(i) says exactly that these resolve without new relations in $G$; otherwise completion adds the relations $g=(r\lt g)(r\rt g)$, which are studied in Section~\ref{sec:collapse}.
\end{remark}

%=====================================================================
\section{Power relations}\label{sec:power}
%=====================================================================

In this section we prove Theorem~\ref{thmA}. By Proposition~\ref{prop:descent}, adding the relations $x^n=1$ changes only the right factor if and only if $x^n\lt g=g$ and the word $x^n\rt g$ is trivial in $C_n*\cdots*C_n$ for all $x\in X$ and $g\in G$. The words $x^n\rt g$ are positive words of length $n$ in the states. Lemma~\ref{lem:positive} decides when such a word is trivial, and Lemma~\ref{lem:cosetpres} translates the resulting condition into the two conditions on $\kappa$ in Theorem~\ref{thmA}. We also allow the relations to be imposed on a subset $B$ of the states only; Theorem~\ref{thm:main} shows that this works only for $B=X$. We then consider different orders on different states, count the families of Theorem~\ref{thmA}, give examples, and compute the abelianization of $M_n$.

Fix $n\ge2$. For a nonempty set $B\subseteq X$ put $R_B=\{x^n:x\in B\}$ and $K_B=F(X)/\ncl{R_B}\cong\bigl(\ast_{x\in B}C_n\bigr)*F(X\setminus B)$.

\begin{lemma}\label{lem:positive}
A positive word $z_1z_2\cdots z_n$ of length $n$ with $z_i\in X$ is trivial in $K_B$ if and only if $z_1=\cdots=z_n\in B$.
\end{lemma}

\begin{proof}
Recall that $K_B$ is the free product of the cyclic groups $\langle x\rangle$, $x\in X$, where $\langle x\rangle\cong C_n$ if $x\in B$ and $\langle x\rangle\cong\mathbb Z$ if $x\notin B$. Group equal neighbouring letters and write the word as a product of maximal blocks
\[
z_1z_2\cdots z_n=y_1^{k_1}y_2^{k_2}\cdots y_s^{k_s},\qquad y_j\in X,\quad y_j\ne y_{j+1},\quad k_j\ge1,\quad k_1+\cdots+k_s=n .
\]
Suppose first that $s\ge2$. Since there are at least two blocks and each has length at least $1$, every $k_j$ satisfies $1\le k_j\le n-1$. Hence $y_j^{k_j}\ne1$ in the factor $\langle y_j\rangle$: if $y_j\in B$ this factor has order $n$, and otherwise it is infinite. Moreover, consecutive blocks lie in different factors, because $y_j\ne y_{j+1}$. So the word is a reduced alternating product of nontrivial elements of the factors, and by the normal form theorem for free products \cite[Ch.~IV, \S1]{LS} it is nontrivial in $K_B$.

Suppose now that $s=1$. Then the word is $y_1^n$. If $y_1\in B$, this is a defining relator of $K_B$, so it is trivial; if $y_1\notin B$, then $y_1$ has infinite order in $K_B$, so $y_1^n\ne1$.
\end{proof}

\begin{lemma}[Coset-preserving families]\label{lem:cosetpres}
Let $\theta$ satisfy the cocycle rule, $\kappa=\theta_{x_H}$, $\rho=\kappa|_H$. The following are equivalent:
\begin{enumerate}
\item[(a)] $\kappa(g)\in Hg$ for all $g\in G$;
\item[(b)] $Ha\,\theta_{x_{Ha}}(g)=Hag$ for all $a,g\in G$; that is, $x\rt(x\lt g)=x\rt g$ for every state $x$.
\end{enumerate}
In this case $\rho(H)\subseteq H$, and for all $a,g\in G$ and $j\ge1$
\begin{equation}\label{eq:thetapower}
\theta_{x_{Ha}}^{\,j}(g)=\kappa^j(a)^{-1}\,\kappa^j(ag).
\end{equation}
Consequently $\theta_x^n=\mathrm{id}$ for every $x\in X$ if and only if $\kappa^n=\mathrm{id}$.
\end{lemma}

\begin{proof}
Recall from \eqref{eq:kappa} that $\theta_{x_{Ha}}(g)=\kappa(a)^{-1}\kappa(ag)$.

(b)$\Rightarrow$(a). Take $a=1$ in (b). Since $\theta_{x_H}=\kappa$, we get $H\kappa(g)=Hg$, that is, $\kappa(g)\in Hg$.

(a)$\Rightarrow$(b). Let $a,g\in G$. By (a), $\kappa(a)=h_1a$ and $\kappa(ag)=h_2ag$ for some $h_1,h_2\in H$. Then
\[
\theta_{x_{Ha}}(g)=\kappa(a)^{-1}\kappa(ag)=a^{-1}h_1^{-1}h_2\,ag,
\qquad\text{so}\qquad
Ha\,\theta_{x_{Ha}}(g)=H\,h_1^{-1}h_2\,ag=Hag .
\]
Since $x_{Ha}\rt u=x_{Hau}$, this is the equation $x\rt(x\lt g)=x\rt g$ for $x=x_{Ha}$.

Assume now (a). For $h\in H$ we get $\rho(h)=\kappa(h)\in Hh=H$, so $\rho(H)\subseteq H$. Consequently $\kappa$ maps every right coset of $H$ into itself: $\kappa(ha)=\rho(h)\kappa(a)\in H\cdot Ha=Ha$. By induction, $\kappa^j(a)\in Ha$ for all $j\ge0$.

We prove \eqref{eq:thetapower} by induction on $j$; the case $j=1$ is \eqref{eq:kappa}. Assume \eqref{eq:thetapower} for some $j\ge1$, and write $\kappa^j(a)=ha$ with $h\in H$. Then $a\,\kappa^j(a)^{-1}=a\,a^{-1}h^{-1}=h^{-1}$, and the induction hypothesis gives
\[
a\,\theta_{x_{Ha}}^{\,j}(g)=a\,\kappa^j(a)^{-1}\kappa^j(ag)=h^{-1}\kappa^j(ag).
\]
Apply $\theta_{x_{Ha}}$ to $\theta_{x_{Ha}}^{\,j}(g)$ and use \eqref{eq:kappa} twice:
\[
\theta_{x_{Ha}}^{\,j+1}(g)=\kappa(a)^{-1}\kappa\bigl(a\,\theta_{x_{Ha}}^{\,j}(g)\bigr)
=\kappa(a)^{-1}\kappa\bigl(h^{-1}\kappa^j(ag)\bigr)
=\kappa(a)^{-1}\rho(h)^{-1}\kappa^{j+1}(ag).
\]
Finally $\rho(h)\kappa(a)=\kappa(ha)=\kappa(\kappa^j(a))=\kappa^{j+1}(a)$, so the right-hand side equals $\kappa^{j+1}(a)^{-1}\kappa^{j+1}(ag)$. This is \eqref{eq:thetapower} for $j+1$.

For the last statement, suppose first that $\theta_x^n=\mathrm{id}$ for every $x$; taking $x=x_H$ gives $\kappa^n=\theta_{x_H}^n=\mathrm{id}$. Conversely, if $\kappa^n=\mathrm{id}$, then \eqref{eq:thetapower} with $j=n$ gives $\theta_{x_{Ha}}^n(g)=a^{-1}\,ag=g$ for all $a$ and $g$.
\end{proof}

\begin{theorem}\label{thm:main}
Let $\theta$ be an admissible family of bijections, $\kappa=\theta_{x_H}$, $n\ge 2$ and $\emptyset\ne B\subseteq X$. The conditions of Proposition~\ref{prop:descent} hold for $R_B$ if and only if
\begin{enumerate}
\item[(C1)] $B=X$;
\item[(C2)] $\kappa(g)\in Hg$ for all $g\in G$;
\item[(C3)] $\kappa^n=\mathrm{id}$.
\end{enumerate}
In this case the group defined by
\[
\bigl\langle X,G\bigm| x_{Ha}\,g=\theta_{x_{Ha}}(g)\,x_{Hag},\ x_{Ha}^n=1\ \ (a,g\in G)\bigr\rangle
\]
is isomorphic to $G\bowtiel(C_n*\cdots*C_n)$, with one free factor for each right coset of $H$, and every element has a unique normal form $g\,w$ with $g\in G$ and $w$ a reduced word in the free product.
\end{theorem}

\begin{proof}
We first compute the two actions of a relator $x^n$ with $x=x_{Ha}\in B$. By \eqref{eq:ax1}, $x^n\lt g=\theta_x^n(g)$. By \eqref{eq:wordaction}, applied to the word $w=x^n$ (so $z_i=x$ and $g_i=\theta_x^{\,n-i}(g)$), and since $x_{Ha}\rt u=x_{Hau}$,
\[
x^n\rt g=x_{Ha\theta_x^{n-1}(g)}\cdots x_{Ha\theta_x(g)}\,x_{Hag}.
\]
This is a positive word of length $n$ whose letters are the states $x_{Ha\theta_x^j(g)}$, $0\le j\le n-1$. By Lemma~\ref{lem:positive}, $x^n\rt g$ lies in $\ncl{R_B}$, that is, it is trivial in $K_B$, if and only if
\begin{equation}\label{eq:allequal}
Ha\,\theta_x^{\,j}(g)=Hag\quad(0\le j\le n-1)\qquad\text{and}\qquad x_{Hag}\in B .
\end{equation}
Thus condition (i) of Proposition~\ref{prop:descent} for $R_B$ says: for all $x=x_{Ha}\in B$ and $g\in G$, we have $\theta_x^n(g)=g$ and \eqref{eq:allequal} holds.

Suppose that this condition holds. Fix $x=x_{Ha}\in B$; this is possible since $B\ne\emptyset$. For any coset $Hb$, take $g=a^{-1}b$; then $Hag=Hb$, and \eqref{eq:allequal} gives $x_{Hb}\in B$. Hence $B=X$, which is (C1). Now every state lies in $B$, and \eqref{eq:allequal} with $j=1$ gives $Ha\,\theta_{x_{Ha}}(g)=Hag$ for all $a,g\in G$. This is (b) of Lemma~\ref{lem:cosetpres}, so (C2) holds. Finally $\theta_x^n(g)=g$ for all states $x$ and all $g$, so $\kappa^n=\mathrm{id}$ by the last statement of Lemma~\ref{lem:cosetpres}; this is (C3).

Conversely, assume (C1)--(C3), and let $x=x_{Ha}$ and $g\in G$. By (C2) and Lemma~\ref{lem:cosetpres}(b), $Ha\,\theta_x(u)=Hau$ for every $u\in G$. Applying this with $u=\theta_x^{\,j-1}(g)$ gives $Ha\,\theta_x^{\,j}(g)=Ha\,\theta_x^{\,j-1}(g)$, and by induction on $j$,
\[
Ha\,\theta_x^{\,j}(g)=Hag\qquad(j\ge0).
\]
So all letters of $x^n\rt g$ are equal to $x_{Hag}$, that is, $x^n\rt g=x_{Hag}^{\,n}\in R_X$; and $x_{Hag}\in X=B$. By (C3) and Lemma~\ref{lem:cosetpres}, $x^n\lt g=\theta_x^n(g)=g$. Hence condition (i) of Proposition~\ref{prop:descent} holds for $R_X$. By that proposition, the group in the statement is isomorphic to $G\bowtiel K_X$, and every element has a unique normal form $g\,w$ with $w\in K_X$. Finally $K_X=F(X)/\ncl{x^n: x\in X}$ is the free product of the cyclic groups $\langle x\rangle\cong C_n$, one for each state, that is, one for each right coset of $H$.
\end{proof}

\begin{remark}
In the automaton $\mathcal A$ of \cite{A}, condition (C2) of Theorem~\ref{thm:main} says that every transition $x\xrightarrow{\,g\mid g'\,}y$ satisfies $x\rt g'=y$: the output letter leads to the same state as the input letter. Condition (C3) says that $\lambda_x^n=\mathrm{id}$ for every state.

The automaton itself is unchanged, so \cite[Theorem~3.10]{A} still computes its covering group. Every $\varphi\in\Cov(\mathcal A)$ permutes $X$ and hence permutes $R_X$; as in \cite[Remark~3.12]{A} it induces an automorphism of $G\bowtiel(C_n*\cdots*C_n)$ fixing $G$ pointwise.
\end{remark}

\begin{remark}
Since $x^{-1}=x^{n-1}$ in $K_X$, the two rules for $x^{-1}g$ must agree. Under (C2) and (C3) they do: $x^{-1}\lt g=\theta_x^{-1}(g)=\theta_x^{n-1}(g)=x^{n-1}\lt g$, and by \eqref{eq:inv} and Lemma~\ref{lem:cosetpres}, $x^{-1}\rt g=x_{Hag}^{-1}=x_{Hag}^{\,n-1}=x^{n-1}\rt g$ in $K_X$. This is of course also a consequence of Proposition~\ref{prop:descent}.
\end{remark}

\subsection{Variable orders}

One may ask for different orders on different states, that is, add the relations $x^{n_x}=1$ with $n_x\ge2$ depending on $x\in X$. The answer is that genuinely different orders cannot occur.

\begin{theorem}\label{thm:variable}
Let $n\colon X\to\mathbb Z_{\ge2}$, $x\mapsto n_x$, and $R=\{x^{n_x}:x\in X\}$. The following are equivalent:
\begin{enumerate}
\item[(i)] the conditions of Proposition~\ref{prop:descent} hold for $R$, that is, $G$ embeds in $M_R$ and $M_R\cong G\bowtiel\bigl(\ast_{x\in X}C_{n_x}\bigr)$ via the natural maps;
\item[(ii)] $n_x=n$ is constant, $\kappa(g)\in Hg$ for all $g\in G$, and $\kappa^n=\mathrm{id}$.
\end{enumerate}
\end{theorem}

\begin{proof}
(ii)$\Rightarrow$(i). If $n_x=n$ for all $x$, then $R=R_X$, and Theorem~\ref{thm:main} with $B=X$ shows that the conditions of Proposition~\ref{prop:descent} hold.

(i)$\Rightarrow$(ii). Assume (i), and put $K=F(X)/\ncl{R}=\ast_{z\in X}C_{n_z}$. Let $x=x_{Ha}\in X$ and $g\in G$. By \eqref{eq:wordaction}, applied to the word $x^{n_x}$, the element $x^{n_x}\rt g$ is a positive word of length $n_x$ in the states, and its last letter is $x\rt g$ (the last letter is $z_k\rt g_k$ with $z_k=x$ and $g_k=g$). By condition (i) of Proposition~\ref{prop:descent}, this word is trivial in $K$.

For $z\in X$ let $k_z\ge0$ be the number of occurrences of the letter $z$ in this word; then $\sum_z k_z=n_x$, the length of the word. The abelianization of $K$ is $\bigoplus_{z\in X}\mathbb Z_{n_z}$, and it sends the word to the vector $(k_z \bmod n_z)_{z\in X}$. Since the word is trivial in $K$, this vector is zero, that is,
\[
n_z\mid k_z\qquad\text{for every } z\in X .
\]
Put $y=x\rt g$. The letter $y$ occurs, so $k_y\ge1$, and since $n_y\mid k_y$ we get $k_y\ge n_y$. Therefore
\[
n_y\le k_y\le\sum_{z}k_z=n_x .
\]
Now let $x=x_{Ha}$ and $y=x_{Hb}$ be arbitrary states. With $g=a^{-1}b$ we have $x\rt g=x_{Hb}=y$, so the inequality gives $n_y\le n_x$. Exchanging the roles of $x$ and $y$ gives $n_x\le n_y$. Hence $n_x=n$ is constant.

Return to the word $x^n\rt g$. Every letter $z$ that occurs satisfies $k_z\ge1$ and $n\mid k_z$, hence $k_z\ge n$; since the total length is $n$, exactly one letter occurs, and it occurs $n$ times. In particular $R=\{x^n:x\in X\}=R_X$, and condition (i) of Proposition~\ref{prop:descent} holds for $R_X$ by assumption. Theorem~\ref{thm:main} with $B=X$ now gives $\kappa(g)\in Hg$ for all $g$ and $\kappa^n=\mathrm{id}$, which completes (ii).
\end{proof}

In the coset-preserving case, different orders collapse to their greatest common divisor.

\begin{proposition}\label{prop:gcd}
Assume that $\kappa(g)\in Hg$ for all $g\in G$, let $n_x\ge1$ for $x\in X$, $d=\gcd\{n_x:x\in X\}$, and suppose that $\kappa^d=\mathrm{id}$. Then the group $M_R$ defined by $\mathcal P$ in \eqref{eq:P} and the relations $x^{n_x}=1$ coincides with $M_d$, and
\[
M_R\cong G\bowtiel(C_d*\cdots*C_d)\qquad\bigl([G:H]\ \text{free factors}\bigr).
\]
\end{proposition}

\begin{proof}
We compare two quotients of the group $M$ defined by $\mathcal P$ in \eqref{eq:P}:
\begin{itemize}
\item $M_R$ is obtained by adding the relations $x^{n_x}=1$ $(x\in X)$, with possibly different exponents for different states;
\item $M_d$ is obtained by adding the relations $x^d=1$ $(x\in X)$, with the same exponent $d$ for all states; for $d\ge2$ this is the group $M_n$ with $n=d$.
\end{itemize}
We show that each family of relations implies the other in $M$. Then both families have the same normal closure in $M$, and the two quotients are the same group: $M_R=M_d$.

Since $d\mid n_x$, the relation $x^d=1$ implies $x^{n_x}=1$. For the converse we work in $M_R$. Let $x=x_{Ha}\in X$ and $g\in G$. Since $d\mid n_x$ and $\kappa^d=\mathrm{id}$, also $\kappa^{n_x}=\mathrm{id}$, so $\theta_x^{n_x}=\mathrm{id}$ by Lemma~\ref{lem:cosetpres}. Moreover, as in the proof of Theorem~\ref{thm:main}, the condition $\kappa(g)\in Hg$ implies that all letters of $x^{n_x}\rt g$ are equal to $x\rt g$, so $x^{n_x}\rt g=(x\rt g)^{n_x}$. Since $x^{n_x}=1$ in $M_R$, \eqref{eq:Lemma27} gives
\[
g=x^{n_x}g=(x^{n_x}\lt g)\,(x^{n_x}\rt g)=\theta_x^{n_x}(g)\,(x\rt g)^{n_x}=g\,(x\rt g)^{n_x},
\]
so $(x\rt g)^{n_x}=1$ in $M_R$. Every state $y=x_{Hb}$ has the form $x\rt g$, with $g=a^{-1}b$, so $y^{n_x}=1$ in $M_R$ for all $x,y\in X$. Fix $y$. Its order in $M_R$ divides every $n_x$, hence divides $d=\gcd\{n_x\}$, and so $y^d=1$ in $M_R$. Thus the relations $x^d=1$ hold in $M_R$, and $M_R=M_d$.

If $d\ge2$, Theorem~\ref{thm:main} applies with $n=d$ (its conditions (C1)--(C3) hold) and gives $M_d\cong G\bowtiel(C_d*\cdots*C_d)$. If $d=1$, then $\kappa=\mathrm{id}$, all output maps are the identity, and adding the relations $x=1$ to $\mathcal P$ leaves only the relations $g=g$; thus $M_1\cong G$, which is the statement with trivial right factor.
\end{proof}

For instance, if $\kappa$ preserves the cosets and $\kappa^2=\mathrm{id}$ (as in Example~\ref{ex:Z6}), prescribing order $4$ on some states and order $6$ on the others gives $d=2$ and $M_R\cong G\bowtiel(C_2*\cdots*C_2)$; and for trivial outputs, if some states get order $2$ and the others order $3$, then $d=1$, all states become trivial and $M_R\cong G$.

\subsection{Counting}

For a finite group $G$ and a subgroup $H$, Theorem~\ref{thm:main} singles out the admissible families for which adding the relations $x^n=1$ leaves $G$ intact and replaces $F(X)$ by $C_n*\cdots*C_n$: these are the families with $\kappa(g)\in Hg$ for all $g$ and $\kappa^n=\mathrm{id}$. Since every family is determined by $\kappa$ \cite[Theorem~2.11]{A}, the number of such families is the number of maps $\kappa$ with these two properties. Under the first property, $\kappa$ is described by an automorphism $\rho$ of $H$ and one element $c_t\in H$ for each element $t\ne1$ of a transversal, and the second property becomes a condition on $\rho$ and on each $c_t$ separately. This leads to an explicit formula. It also shows how large the class of Theorem~\ref{thm:main} is compared with the automorphic families, which are the constant families $\theta_x=\psi\in\Aut(G)$.

\begin{theorem}\label{thm:count}
Let $G$ be finite, $H\le G$, $m=[G:H]$ and $n\ge2$. For $\rho\in\Aut(H)$ put
\[
Z_n(\rho)=\{c\in H:\ \rho^{n-1}(c)\cdots\rho(c)\,c=1\}.
\]
The number of admissible families $\theta$ satisfying the conditions of Theorem~\ref{thm:main} equals
\[
\sum_{\substack{\rho\in\Aut(H)\\ \rho^n=\mathrm{id}}}|Z_n(\rho)|^{\,m-1}.
\]
Among them, exactly $\bigl|\{\psi\in\Aut(G):\psi(g)g^{-1}\in H\text{ for all }g,\ \psi^n=\mathrm{id}\}\bigr|$ are constant (automorphic) families; in all the others no output map is a homomorphism.
\end{theorem}

\begin{proof}
By \cite[Theorem~2.11]{A} the admissible families correspond bijectively to the maps $\kappa\colon G\to G$ with $\kappa(hg)=\rho(h)\kappa(g)$ $(h\in H,\ g\in G)$, where $\rho=\kappa|_H$, and the family consists of bijections if and only if $\kappa$ is bijective. So we count the maps $\kappa$ with this property that satisfy conditions (C2) and (C3) of Theorem~\ref{thm:main}, that is, $\kappa(g)\in Hg$ for all $g$ and $\kappa^n=\mathrm{id}$; condition (C1), $B=X$, concerns only the relations and not $\kappa$. Condition (C3) already makes $\kappa$ bijective, with inverse $\kappa^{n-1}$.

Let $T$ be a right transversal with $1\in T$, and let $\kappa$ be such a map. By Lemma~\ref{lem:cosetpres}, $\rho(H)\subseteq H$. Since $\kappa$ is injective, $\rho\colon H\to H$ is injective, hence $\rho\in\Aut(H)$ because $H$ is finite. By (C2), $\kappa(t)=c_t\,t$ with $c_t\in H$ for $t\in T$, and $c_1=\kappa(1)=1$. Then
\begin{equation}\label{eq:kappaht}
\kappa(ht)=\rho(h)\kappa(t)=\rho(h)\,c_t\,t\qquad(h\in H,\ t\in T),
\end{equation}
so $\kappa$ is determined by the pair $\bigl(\rho,(c_t)_{t\in T\setminus\{1\}}\bigr)$. Conversely, let $\rho\in\Aut(H)$ and $c_t\in H$ $(t\in T\setminus\{1\})$ be arbitrary, put $c_1=1$, and define $\kappa$ by \eqref{eq:kappaht}. For $h'\in H$ we have $\kappa(h'ht)=\rho(h'h)c_t\,t=\rho(h')\kappa(ht)$, so $\kappa$ has the required property; $\kappa(ht)\in Ht$, so (C2) holds; and $\kappa$ restricted to each coset $Ht$ is the bijection $ht\mapsto\rho(h)c_tt$ of $Ht$, so $\kappa$ is bijective. Thus the maps $\kappa$ satisfying (C2) correspond bijectively to the pairs $\bigl(\rho,(c_t)\bigr)$ with $\rho\in\Aut(H)$ and $c_t\in H$.

We now express (C3) in terms of this pair. Put $\nu_j(c)=\rho^{j-1}(c)\cdots\rho(c)\,c$ for $j\ge1$. We claim that
\[
\kappa^j(ht)=\rho^j(h)\,\nu_j(c_t)\,t\qquad(j\ge1).
\]
For $j=1$ this is \eqref{eq:kappaht}. If it holds for $j$, then, since $\rho^j(h)\nu_j(c_t)\in H$, \eqref{eq:kappaht} gives
\[
\kappa^{j+1}(ht)=\rho\bigl(\rho^j(h)\nu_j(c_t)\bigr)\,c_t\,t=\rho^{j+1}(h)\,\rho\bigl(\nu_j(c_t)\bigr)\,c_t\,t=\rho^{j+1}(h)\,\nu_{j+1}(c_t)\,t .
\]
Hence $\kappa^n=\mathrm{id}$ if and only if $\rho^n(h)\nu_n(c_t)=h$ for all $h\in H$ and $t\in T$. Taking $t=1$ (where $c_1=1$) gives $\rho^n=\mathrm{id}$, and then taking $h=1$ gives $\nu_n(c_t)=1$, that is, $c_t\in Z_n(\rho)$; conversely, these two conditions give $\kappa^n=\mathrm{id}$. So for each $\rho\in\Aut(H)$ with $\rho^n=\mathrm{id}$, each of the $m-1$ elements $c_t$, $t\in T\setminus\{1\}$, can be chosen independently in $Z_n(\rho)$, which gives $|Z_n(\rho)|^{m-1}$ maps $\kappa$. Summing over $\rho$ gives the formula.

For the last statement, let $\theta$ be one of these families. If some output map is a homomorphism, then by \cite[Corollary~2.14]{A} all output maps are equal to one map $\psi$; then $\kappa=\theta_{x_H}=\psi$, and $\psi$ is a bijective homomorphism, that is, $\psi\in\Aut(G)$. In this case (C2) and (C3) read $\psi(g)g^{-1}\in H$ for all $g$ and $\psi^n=\mathrm{id}$. Conversely, every $\psi\in\Aut(G)$ with these two properties gives the constant family $\theta_x=\psi$, which satisfies (C2) and (C3). Different $\psi$ give different families, so the constant families are counted by the set in the statement, and in every other family no output map is a homomorphism.
\end{proof}

Note that $Z_n(\mathrm{id})=\{c\in H: c^n=1\}$. Table~\ref{tab:counts} lists the numbers for small groups; they were also confirmed by a direct computer check of conditions (C1)--(C3) for every family.

\begin{table}[ht]
\centering
\begin{tabular}{lcccc}
\toprule
$(G,H)$ & $m$ & $n=2$: all / automorphic & $n=3$: all / automorphic\\
\midrule
$(\mathbb Z_6,\mathbb Z_2)$ & 3 & 4 / 1 & 1 / 1\\
$(\mathbb Z_6,\mathbb Z_3)$ & 2 & 4 / 2 & 3 / 1\\
$(\mathbb Z_9,\mathbb Z_3)$ & 3 & 10 / 1 & 9 / 3\\
$(\mathbb Z_3\times\mathbb Z_3,\mathbb Z_3)$ & 3 & 10 / 4 & 9 / 3\\
$(S_3,C_2)$ & 3 & 4 / 1 & 1 / 1\\
$(S_3,C_3)$ & 2 & 4 / 4 & 3 / 3\\
$(D_4,Z(D_4))$ & 4 & 8 / 4 & 1 / 1\\
$(D_4,\langle s\rangle)$ & 4 & 8 / 1 & 1 / 1\\
$(D_4,\langle r\rangle)$ & 2 & 6 / 6 & 1 / 1\\
$(D_4,\{1,r^2,s,r^2s\})$ & 2 & 10 / 4 & 9 / 1\\
$(A_4,V_4)$ & 3 & 28 / 4 & 33 / 9\\
\bottomrule
\end{tabular}
\caption{Numbers of families satisfying Theorem~\ref{thm:main}. Here $D_4=\langle r,s\mid r^4=s^2=1,\ srs=r^{-1}\rangle$ has order $8$.}
\label{tab:counts}
\end{table}

\begin{example}\label{ex:countZ6}
We now compute the entries for $(\mathbb Z_6,\mathbb Z_3)$ in Table~\ref{tab:counts} from Theorem~\ref{thm:count}. Let $G=\mathbb Z_6$ and $H=\{0,2,4\}\cong\mathbb Z_3$, written additively, so that $m=[G:H]=2$, and take $T=\{0,1\}$. The group $\Aut(H)$ consists of $\rho=\mathrm{id}$ and $\rho=-\mathrm{id}$. In additive notation $Z_n(\rho)=\{c\in H:\ \rho^{n-1}(c)+\cdots+\rho(c)+c=0\}$, and each family is given by $\kappa(h+t)=\rho(h)+c_t+t$ with $c_0=0$ and $c_1=c\in Z_n(\rho)$.

\emph{$n=2$.} Both automorphisms satisfy $\rho^2=\mathrm{id}$. For $\rho=\mathrm{id}$ the condition is $2c=0$, which in $H\cong\mathbb Z_3$ gives only $c=0$; so $|Z_2(\mathrm{id})|=1$. For $\rho=-\mathrm{id}$ the condition is $-c+c=0$, which holds for all $c\in H$; so $|Z_2(-\mathrm{id})|=3$. Theorem~\ref{thm:count} gives $1^{1}+3^{1}=4$ families. Explicitly, $\rho=\mathrm{id}$, $c=0$ gives $\kappa=\mathrm{id}$, and $\rho=-\mathrm{id}$ gives
\[
\kappa(h)=-h,\qquad \kappa(h+1)=-h+c+1\qquad(h\in H,\ c\in\{0,2,4\}).
\]
For $c=4$ this is $\kappa(g)=-g$, an automorphism; for $c=0$ and $c=2$, $\kappa$ is not a homomorphism, since $\kappa(1)+\kappa(1)\ne\kappa(2)=-2$ (indeed $\kappa(1)=1$, respectively $3$). The automorphisms $\psi\in\Aut(\mathbb Z_6)=\{\pm\mathrm{id}\}$ both satisfy $\psi(g)-g\in H$ and $\psi^2=\mathrm{id}$, so exactly $2$ of the $4$ families are automorphic.

\emph{$n=3$.} Now only $\rho=\mathrm{id}$ satisfies $\rho^3=\mathrm{id}$, and the condition $3c=0$ holds for all $c\in H$; so there are $|Z_3(\mathrm{id})|^{1}=3$ families, $\kappa(h+1)=h+c+1$ with $c\in\{0,2,4\}$. Among the automorphisms only $\psi=\mathrm{id}$ satisfies $\psi^3=\mathrm{id}$, so exactly one of them is automorphic.

This gives the entries $4\,/\,2$ and $3\,/\,1$ of Table~\ref{tab:counts}.
\end{example}

\subsection{Examples}

We illustrate Theorem~\ref{thm:main} with four families, all non-automorphic. In each case we describe $\kappa$, compute the output maps, check conditions (C2) and (C3), and write down an explicit presentation of the resulting product. Since every group $G$ in these examples is generated by elements of finite order, it suffices in \eqref{eq:P} to take $g$ in a generating set; this is explained in Example~\ref{ex:Z6}. Example~\ref{ex:Z6} is a finite family with $n=2$ taken from \cite{A}; it is used again in Sections~\ref{sec:collapse} and~\ref{sec:comm}. For the finite examples we also list all families on the same pair $(G,H)$ given by Theorem~\ref{thm:count}. In Examples~\ref{ex:Z6} and~\ref{ex:Z9} they all define the same abstract group, but with different Zappa--Sz\'ep decompositions, which are distinguished by the covering group of the automaton; in Example~\ref{ex:D4} the automorphic and the non-automorphic families give non-isomorphic groups. Example~\ref{ex:CpCq} shows that $G$ may be infinite. Examples~\ref{ex:Z9} and~\ref{ex:D4} have $n=3$, on an abelian and on a non-abelian group; in the second one $\rho$ does not extend to an automorphism of $G$.

\begin{example}[$n=2$, from {\cite[Example~2.15]{A}}]\label{ex:Z6}
Let $G=\mathbb Z_6$, written additively, and $H=\{0,3\}$. There are three cosets $a+H$, $a\in\{0,1,2\}$, and we write $x_a$ for the corresponding state, so that $x_a\rt g=x_{a+g\bmod 3}$. Take the transversal $T=\{0,1,2\}$, $\rho=\mathrm{id}_H$, and define $\kappa$ by $\kappa(h+t)=h+\kappa(t)$ with
\[
\kappa(0)=0,\qquad\kappa(1)=1,\qquad\kappa(2)=5;
\]
that is, $\kappa$ interchanges $2$ and $5$ and fixes the other elements. By \eqref{eq:kappa}, in additive notation $\theta_{x_a}(g)=\kappa(a+g)-\kappa(a)$. For instance $\theta_{x_1}(1)=\kappa(2)-\kappa(1)=4$ and $\theta_{x_1}(4)=\kappa(5)-\kappa(1)=1$, while $\theta_{x_1}$ fixes $0,2,3,5$. Computing all values in this way, the output maps, written as permutations of $\mathbb Z_6$, are
\[
\theta_{x_0}=(2\,5),\qquad \theta_{x_1}=(1\,4),\qquad \theta_{x_2}=(1\,4)(2\,5).
\]
They satisfy the cocycle rule by \cite[Theorem~2.11]{A}, and none of them is a homomorphism; for instance $\theta_{x_0}(1)+\theta_{x_0}(1)=2\neq5=\theta_{x_0}(2)$. This is the family of \cite[Example~2.15]{A}. Each output map either fixes an element or adds $3$ to it (it interchanges $1$ and $4$, or $2$ and $5$); since $3\in H$, every element stays in its coset, so $\kappa(g)\in g+H$ and (C2) holds. Each output map is an involution, so (C3) holds with $n=2$.

We write the presentation explicitly. Write $\mathbb Z_6$ multiplicatively as $\langle u\mid u^6\rangle$, with $u$ corresponding to $1$, so that the element $k\in\mathbb Z_6$ is $u^k$. The relations of $\mathcal P$ in \eqref{eq:P} are $x_a\,u^k=u^{\theta_{x_a}(k)}\,x_{a+k\bmod3}$ for $a\in\{0,1,2\}$ and $k\in\mathbb Z_6$. It suffices to keep those with $k=1$: if the relations hold for $g_1$ and $g_2$, then by the cocycle rule
\[
x\,g_1g_2=\theta_x(g_1)\,(x\rt g_1)\,g_2=\theta_x(g_1)\,\theta_{x\rt g_1}(g_2)\,(x\rt g_1g_2)=\theta_x(g_1g_2)\,(x\rt g_1g_2),
\]
so all relations follow from those with $k=1$. Since $\theta_{x_0}(1)=1$ and $\theta_{x_1}(1)=\theta_{x_2}(1)=4$, these are
\[
x_0\,u=u\,x_1,\qquad x_1\,u=u^4\,x_2,\qquad x_2\,u=u^4\,x_0 .
\]
Hence Theorem~\ref{thm:main} gives
\[
\bigl\langle u,x_0,x_1,x_2\bigm| u^6,\ x_0u=u\,x_1,\ x_1u=u^4x_2,\ x_2u=u^4x_0,\ x_0^2,\ x_1^2,\ x_2^2\bigr\rangle\cong\mathbb Z_6\bowtiel(C_2*C_2*C_2),
\]
and no output map is a homomorphism. With $n=3$ condition (C3) fails; see Example~\ref{ex:collapse}.

\emph{Other families on the same pair.} By Theorem~\ref{thm:count}, $(\mathbb Z_6,\{0,3\})$ carries $4$ families satisfying (C1)--(C3) for $n=2$: here $\Aut(H)$ is trivial, so $\rho=\mathrm{id}$, $Z_2(\mathrm{id})=H$, and $\kappa$ is determined by $\kappa(1)\in\{1,4\}$ and $\kappa(2)\in\{2,5\}$. Since $\theta_{x_a}(1)=\kappa(a+1)-\kappa(a)$, the corresponding relations $x_au=u^{\theta_{x_a}(1)}x_{a+1}$ have the exponents
\[
\begin{array}{c|c|c}
\kappa(1),\ \kappa(2) & \theta_{x_0}(1),\ \theta_{x_1}(1),\ \theta_{x_2}(1) & \\ \hline
1,\ 2 & 1,\ 1,\ 1 & \kappa=\mathrm{id},\ \text{automorphic}\\
1,\ 5 & 1,\ 4,\ 4 & \text{not automorphic (the family above)}\\
4,\ 2 & 4,\ 4,\ 1 & \text{not automorphic}\\
4,\ 5 & 4,\ 1,\ 4 & \text{not automorphic}
\end{array}
\]
The last two families are obtained from the family above by renaming the states: for $\kappa(1)=4$, $\kappa(2)=2$ the map $\kappa$ equals $\theta_{x_1}$ of the family above, and its output maps are $\theta_{x_1},\theta_{x_2},\theta_{x_0}$, in this order; for $\kappa(1)=4$, $\kappa(2)=5$ the map $\kappa$ equals $\theta_{x_2}$. Accordingly, the identity on $u$ together with a cyclic shift of the states maps one presentation onto the other. So, up to renaming the states, the family above is the only non-automorphic one on this pair.

All four families give isomorphic groups. Indeed, $\kappa^2=\mathrm{id}$ in each case, so by Remark~\ref{rem:NL} the group is $G\ast_H(H\rtimes_\rho C_2)$, which depends only on $\rho=\mathrm{id}$:
\[
M_2\cong\mathbb Z_6\ast_{\mathbb Z_2}(\mathbb Z_2\times C_2)
\]
in all four cases; in accordance with this, Proposition~\ref{prop:ab} gives $M_2^{ab}\cong\mathbb Z_6\times\mathbb Z_2$ for each of them. What distinguishes the family above from the automorphic one is the Zappa--Sz\'ep decomposition $M_2=G\,(C_2*C_2*C_2)$, that is, the mutual actions of the two factors, and with it the automaton. For $\kappa=\mathrm{id}$ the outputs are trivial and $\Cov(\mathcal A)\cong N_G(H)/H\cong\mathbb Z_3$ \cite[Corollary~3.11]{A}, whereas for the family above $\Cov(\mathcal A)$ is trivial \cite[Remark~3.14]{A}. Thus one abstract group can carry several Zappa--Sz\'ep decompositions over the same pair $(G,H)$, and the covering group distinguishes them.
\end{example}

\begin{example}[$n=2$, infinite, from {\cite[Example~2.9]{A}}]\label{ex:CpCq}
Let $G=C_p*C_q=\langle s,t\mid s^p,\ t^q\rangle$ with $p$ even and $q>2$ (in the notation of \cite{A}, $C_n*C_m$). Since $p$ is even, $s\mapsto1$, $t\mapsto0$ defines an epimorphism $\varphi\colon G\to\mathbb Z_2$; let $H=\ker\varphi$. There are two cosets, $H$ and $Hs$, and we write $x_0=x_H$ and $x_1=x_{Hs}$, so that $x_i\rt g=x_{i+\varphi(g)\bmod2}$. The output maps are defined on the generators by
\[
\theta_{x_0}(s)=\theta_{x_1}(s)=s,\qquad \theta_{x_0}(t)=t,\qquad \theta_{x_1}(t)=t^{-1},
\]
and extended to $G$ by the cocycle rule; \cite[Example~2.9]{A} shows that this gives well-defined bijections satisfying the cocycle rule. Concretely, write $g$ in reduced form as an alternating product of syllables $s^{a}$ $(0<a<p)$ and $t^{b}$ $(0<b<q)$. Reading $g$ from the left, starting in the state $x$, the map $\theta_x$ fixes every $s$-syllable, and it sends a $t$-syllable $t^b$ to $t^b$ if the current state is $x_0$ and to $t^{-b}$ if it is $x_1$; the current state changes exactly at the $s$-syllables with odd exponent. None of the output maps is a homomorphism: $\theta_{x_0}(st)=s\,\theta_{x_1}(t)=st^{-1}$, whereas $\theta_{x_0}(s)\theta_{x_0}(t)=st$, and $t^{-1}\ne t$ since $q>2$.

We check the conditions of Theorem~\ref{thm:main} with $n=2$. Since $\theta_x$ does not change the $s$-syllables, $\varphi(\theta_x(g))=\varphi(g)$, that is, $\theta_x(g)\in Hg$; in particular $\kappa=\theta_{x_0}$ satisfies (C2). Applying $\theta_x$ twice passes through the same states, because the $s$-syllables are unchanged, so every $t$-syllable is either fixed twice or inverted twice; hence $\theta_x^2=\mathrm{id}$, which is (C3). Therefore the group obtained by adding $x_0^2=x_1^2=1$ is $G\bowtiel(C_2*C_2)$, an infinite Zappa--Sz\'ep product with non-automorphic output maps.

Explicitly, as in Example~\ref{ex:Z6}, the relations of $\mathcal P$ in \eqref{eq:P} follow from those with $g$ a generator, because every element of $G$ is a product of the generators $s$ and $t$, which have finite order. Since $x_i\rt s=x_{i+1\bmod2}$ and $x_i\rt t=x_i$, these relations are
\[
x_0\,s=s\,x_1,\qquad x_1\,s=s\,x_0,\qquad x_0\,t=t\,x_0,\qquad x_1\,t=t^{-1}x_1 ,
\]
and so
\[
\begin{aligned}
\bigl\langle s,t,x_0,x_1\bigm|\ & s^p,\ t^q,\ x_0^2,\ x_1^2,\\
& x_0s=s\,x_1,\ x_1s=s\,x_0,\ x_0t=t\,x_0,\ x_1t=t^{-1}x_1\bigr\rangle\cong(C_p*C_q)\bowtiel(C_2*C_2).
\end{aligned}
\]
Since $G$ is infinite, Theorem~\ref{thm:count} does not apply, and we do not try to list the other families on this pair.
\end{example}

\begin{example}[$n=3$, abelian]\label{ex:Z9}
Let $G=\mathbb Z_9$, written additively, and $H=\{0,3,6\}$. There are three cosets $a+H$, $a\in\{0,1,2\}$; we write $x_a$ for the corresponding state, so that $x_a\rt g=x_{a+g\bmod3}$. Take $\rho=\mathrm{id}$, $T=\{0,1,2\}$, $c_1=3$, $c_2=0$; that is,
\[
\kappa(g)=g+3\ \ (g\equiv1\bmod 3),\qquad \kappa(g)=g\ \ \text{otherwise}.
\]
Then $\kappa$ preserves the cosets, since $\kappa(g)-g\in\{0,3\}\subseteq H$; $\kappa^3=\mathrm{id}$, since $\kappa$ adds $3$ to the elements $\equiv1\bmod3$ and $3\cdot3=9\equiv0$; and $\kappa$ is not a homomorphism since $\kappa(1)+\kappa(1)=8\ne2=\kappa(2)$. By \eqref{eq:kappa}, $\theta_{x_a}(g)=\kappa(a+g)-\kappa(a)$; for instance $\theta_{x_1}(1)=\kappa(2)-\kappa(1)=2-4=-2=7$. The output maps are
\[
\theta_{x_0}=\kappa,\qquad \theta_{x_1}(g)=\begin{cases}g,&g\equiv0\\ g-3,&\text{otherwise,}\end{cases}\qquad
\theta_{x_2}(g)=\begin{cases}g+3,&g\equiv2\\ g,&\text{otherwise,}\end{cases}
\]
all of order $3$. By Theorem~\ref{thm:main}, adding $x_a^3=1$ gives $\mathbb Z_9\bowtiel(C_3*C_3*C_3)$. Explicitly, write $\mathbb Z_9=\langle u\mid u^9\rangle$ with $u$ corresponding to $1$. As in Example~\ref{ex:Z6}, it suffices to keep the relations with $g=u$, and $\theta_{x_0}(1)=4$, $\theta_{x_1}(1)=7$, $\theta_{x_2}(1)=1$; so
\[
\bigl\langle u,x_0,x_1,x_2\bigm| u^9,\ x_0u=u^4x_1,\ x_1u=u^7x_2,\ x_2u=u\,x_0,\ x_0^3,\ x_1^3,\ x_2^3\bigr\rangle\cong\mathbb Z_9\bowtiel(C_3*C_3*C_3).
\]

\emph{Other families on the same pair.} Here $\Aut(H)=\{\pm\mathrm{id}\}$, and only $\rho=\mathrm{id}$ satisfies $\rho^3=\mathrm{id}$. Since $Z_3(\mathrm{id})=\{c\in H:3c=0\}=H$, Theorem~\ref{thm:count} gives $3^2=9$ families, given by $\kappa(1)\in\{1,4,7\}$ and $\kappa(2)\in\{2,5,8\}$. The exponents in the relations $x_au=u^{\theta_{x_a}(1)}x_{a+1}$ are as follows:
\[
\begin{array}{c|c|c}
\kappa(1),\ \kappa(2) & \theta_{x_0}(1),\ \theta_{x_1}(1),\ \theta_{x_2}(1) & \\ \hline
1,\ 2 & 1,\ 1,\ 1 & \text{automorphic } (\kappa=\mathrm{id})\\
4,\ 8 & 4,\ 4,\ 4 & \text{automorphic } (\kappa(g)=4g)\\
7,\ 5 & 7,\ 7,\ 7 & \text{automorphic } (\kappa(g)=7g)\\
4,\ 2 & 4,\ 7,\ 1 & \text{not automorphic (the family above)}\\
7,\ 8 & 7,\ 1,\ 4 & \text{not automorphic}\\
1,\ 5 & 1,\ 4,\ 7 & \text{not automorphic}\\
1,\ 8 & 1,\ 7,\ 4 & \text{not automorphic}\\
4,\ 5 & 4,\ 1,\ 7 & \text{not automorphic}\\
7,\ 2 & 7,\ 4,\ 1 & \text{not automorphic}
\end{array}
\]
The three automorphic families are the multiplications by $1$, $4$ and $7$, the automorphisms $\psi$ of $\mathbb Z_9$ with $\psi(g)-g\in H$ and $\psi^3=\mathrm{id}$. The six non-automorphic families are exactly those whose three exponents are distinct. The first three of them in the table are obtained from each other by renaming the states cyclically, as in Example~\ref{ex:Z6}, and the automorphism $g\mapsto-g$ of $\mathbb Z_9$, which preserves $H$, carries them to the last three \cite[Remark~2.16]{A}. So, up to renaming the states and automorphisms of $G$, the family above is the only non-automorphic one on this pair. As in Example~\ref{ex:Z6}, all nine families have $\rho=\mathrm{id}$ and therefore give the same abstract group $M_3\cong\mathbb Z_9\ast_{\mathbb Z_3}(\mathbb Z_3\times C_3)$, while the covering group is $\mathbb Z_9/H\cong\mathbb Z_3$ for the automorphic families and trivial for the others.
\end{example}

\begin{example}[$n=3$, non-abelian]\label{ex:D4}
Let $G=D_4$, $H=\{1,r^2,s,r^2s\}\cong V_4$, $T=\{1,r\}$, and let $\rho\in\Aut(H)$ be the $3$-cycle $r^2\mapsto s\mapsto r^2s\mapsto r^2$; it does not extend to an automorphism of $D_4$, since $r^2$ is central and $s$ is not. Put $\kappa(h)=\rho(h)$ and $\kappa(hr)=\rho(h)r$ for $h\in H$. Then $\kappa(g)\in Hg$, since $\kappa(h)\in H$ and $\kappa(hr)\in Hr$; $\kappa^3=\mathrm{id}$, since $\kappa^3(h)=\rho^3(h)=h$ and $\kappa^3(hr)=\rho^3(h)r=hr$; and $\kappa$ is not a homomorphism, since $\kappa(r)^2=r^2\ne s=\kappa(r^2)$. By \eqref{eq:kappa}, $\theta_{x_{Hr}}(g)=\kappa(r)^{-1}\kappa(rg)=r^{-1}\kappa(rg)$. The two output maps are
\[
\begin{array}{c|cccccccc}
g & 1 & r & r^2 & r^3 & s & rs & r^2s & r^3s\\ \hline
\theta_{x_H}(g) & 1 & r & s & r^3s & r^2s & r^3 & r^2 & rs\\
\theta_{x_{Hr}}(g) & 1 & r^3s & r^2s & r^3 & r^2 & r & s & rs
\end{array}
\]
each a product of two $3$-cycles. As in Example~\ref{ex:Z6}, the relations of $\mathcal P$ in \eqref{eq:P} follow from those with $g\in\{r,s\}$. We have $Hr\ne H$, $Hr\cdot r=Hr^2=H$, $Hs=H$ and $Hr\cdot s=Hr$ (the last because $r\,s\,r^{-1}=r^2s\in H$), so $x_H\rt r=x_{Hr}$, $x_{Hr}\rt r=x_H$, $x_H\rt s=x_H$ and $x_{Hr}\rt s=x_{Hr}$. Reading $\theta_x(r)$ and $\theta_x(s)$ from the table, the relations are
\[
x_H\,r=r\,x_{Hr},\qquad x_H\,s=r^2s\,x_H,\qquad x_{Hr}\,r=r^3s\,x_H,\qquad x_{Hr}\,s=r^2\,x_{Hr}.
\]
Thus
\[
\begin{aligned}
\bigl\langle r,s,x_H,x_{Hr}\bigm|\ & r^4,\ s^2,\ (sr)^2,\ x_H^3,\ x_{Hr}^3,\\
& x_Hr=r\,x_{Hr},\ x_Hs=r^2s\,x_H,\ x_{Hr}r=r^3s\,x_H,\ x_{Hr}s=r^2x_{Hr}\bigr\rangle\cong D_4\bowtiel(C_3*C_3).
\end{aligned}
\]

\emph{Other families on the same pair.} Here $H\cong V_4$, so $\Aut(H)\cong S_3$ permutes the three involutions $r^2,s,r^2s$, and $\rho^3=\mathrm{id}$ holds for $\rho=\mathrm{id}$ and for the two $3$-cycles $\rho_0$ (the map above) and $\rho_0^{-1}$. For $\rho=\mathrm{id}$, $Z_3(\mathrm{id})=\{c\in H:c^3=1\}=\{1\}$. For $\rho=\rho_0^{\pm1}$ and $c\ne1$, the elements $c,\rho(c),\rho^2(c)$ are the three involutions of $H$, whose product is $1$; so $Z_3(\rho_0^{\pm1})=H$. Since $m=2$, Theorem~\ref{thm:count} gives $1+4+4=9$ families, in accordance with Table~\ref{tab:counts}. Only $\kappa=\mathrm{id}$ is automorphic, because $\Aut(D_4)$ has order $8$ and so contains no element of order $3$. A computer check shows that, up to renaming the states and automorphisms of $D_4$ preserving $H$, the eight non-automorphic families fall into two classes of four, one of which contains the family above.

In contrast with Examples~\ref{ex:Z6} and~\ref{ex:Z9}, here the families do not all give the same abstract group, because $\rho$ is not the same for all of them. By Remark~\ref{rem:NL}, $M_3\cong G\ast_H(H\rtimes_\rho C_3)$. For $\kappa=\mathrm{id}$ this is $D_4\ast_{V_4}(V_4\times C_3)$, with abelianization $\mathbb Z_2^2\times\mathbb Z_3$; for the eight families with $\rho=\rho_0^{\pm1}$ it is $D_4\ast_{V_4}(V_4\rtimes C_3)=D_4\ast_{V_4}A_4$, with abelianization $\mathbb Z_6$ (Example~\ref{ex:abD4}). The covering group is $D_4/H\cong\mathbb Z_2$ for $\kappa=\mathrm{id}$ and trivial for the other eight families.
\end{example}

\subsection{Abelianization}

Recall that $M_n$ denotes the group defined by $\mathcal P$ in \eqref{eq:P} together with all relations $x^n=1$, $x\in X$. For a group $\Gamma$ we write $\Gamma^{ab}=\Gamma/[\Gamma,\Gamma]$ for its abelianization, the largest abelian quotient of $\Gamma$, and we write abelian groups additively. Proposition~\ref{prop:ab} below computes the abelianization of $M_n$ for every admissible family; it does not assume the conditions (C1)--(C3) of Theorem~\ref{thm:main}. When these conditions hold, $M_n=G\bowtiel(C_n*\cdots*C_n)$, and the proposition gives the abelianization of this product. When they fail, $M_n$ may be hard to determine, and its abelianization is a first invariant that is easy to compute; it is used as a check in Examples~\ref{ex:triangle} and~\ref{ex:collapse}, and to distinguish non-isomorphic groups in Example~\ref{ex:D4}.

\begin{proposition}\label{prop:ab}
Let $\theta$ be an admissible family of bijections, $\kappa=\theta_{x_H}$, $\rho=\kappa|_H$, and $n\ge1$. Let $A_0$ be the subgroup of $G^{ab}$ generated by the images of
\[
h^{-1}\rho(h)\ \ (h\in H)\qquad\text{and}\qquad \bigl(g^{-1}\kappa(g)\bigr)^n\ \ (g\in G).
\]
Then
\[
M_n^{ab}\cong G^{ab}/A_0\ \times\ \mathbb Z_n ,
\]
where the factor $\mathbb Z_n$ is generated by the image of $x_H$, and the image of $x_{Hg}$ is $x_H+g-\kappa(g)$ (written additively).
\end{proposition}

\begin{proof}
Put $Q=G^{ab}/A_0\times\mathbb Z_n$, write $\bar g$ for the image of $g\in G$ in $G^{ab}/A_0$, and let $z$ be a generator of $\mathbb Z_n$. We construct homomorphisms $\Phi\colon M_n^{ab}\to Q$ and $\Psi\colon Q\to M_n^{ab}$ and show that they are inverse to each other. All groups in this proof are abelian and written additively.

\emph{Step 1: relations in $M_n^{ab}$.} We use the same letters for elements of $M_n$ and their images in $M_n^{ab}$. The relation of \eqref{eq:P} with $a=1$ reads $x_H\,g=\kappa(g)\,x_{Hg}$; in $M_n^{ab}$ it becomes
\begin{equation}\label{eq:abx}
x_{Hg}=x_H+g-\kappa(g)\qquad(g\in G).
\end{equation}
For $h\in H$ we have $x_{Hh}=x_H$ and $\kappa(h)=\rho(h)$, so \eqref{eq:abx} gives $h-\rho(h)=0$. The relation $x_{Hg}^n=1$ gives $n\,x_{Hg}=0$, that is, $n\,x_H+n\bigl(g-\kappa(g)\bigr)=0$; for $g=1$ this is $n\,x_H=0$, since $\kappa(1)=1$, and subtracting it gives $n\bigl(g-\kappa(g)\bigr)=0$. Thus in $M_n^{ab}$
\begin{equation}\label{eq:abcond}
h-\rho(h)=0\ \ (h\in H),\qquad n\bigl(g-\kappa(g)\bigr)=0\ \ (g\in G),\qquad n\,x_H=0 .
\end{equation}

\emph{Step 2: the map $\Psi$.} By the first two relations in \eqref{eq:abcond}, the homomorphism $G\to M_n^{ab}$ vanishes on the generators of $A_0$, so it induces a homomorphism $G^{ab}/A_0\to M_n^{ab}$, $\bar g\mapsto g$. By the third relation, $z\mapsto x_H$ defines a homomorphism $\mathbb Z_n\to M_n^{ab}$. Together they give $\Psi\colon Q\to M_n^{ab}$, $\Psi(\bar g,kz)=g+k\,x_H$.

\emph{Step 3: the map $\Phi$.} Define $\Phi$ on the generators of $M_n$ by
\[
\Phi(g)=(\bar g,0)\quad(g\in G),\qquad \Phi(x_{Hg})=\bigl(\bar g-\overline{\kappa(g)},\,z\bigr)\quad(x_{Hg}\in X).
\]
This is well defined on $X$: if $Hg=Hg'$, write $g'=hg$ with $h\in H$; then $\kappa(hg)=\rho(h)\kappa(g)$ and $\bar h=\overline{\rho(h)}$, so $\overline{hg}-\overline{\kappa(hg)}=\bar h+\bar g-\overline{\rho(h)}-\overline{\kappa(g)}=\bar g-\overline{\kappa(g)}$. We check that $\Phi$ respects the defining relations of $M_n$. The relations of $G$ hold because $g\mapsto\bar g$ is a homomorphism. For $x^n=1$: $n\,\Phi(x_{Hg})=\bigl(n(\bar g-\overline{\kappa(g)}),\,nz\bigr)=(0,0)$, because $n(\bar g-\overline{\kappa(g)})$ is the image of $\bigl(g^{-1}\kappa(g)\bigr)^{-n}\in A_0$. For the mixed relation $x_{Ha}\,g=\theta_{x_{Ha}}(g)\,x_{Hag}$, the left-hand side is sent to
\[
\bigl(\bar a-\overline{\kappa(a)}+\bar g,\ z\bigr).
\]
By \eqref{eq:kappa}, $\theta_{x_{Ha}}(g)=\kappa(a)^{-1}\kappa(ag)$, so the right-hand side is sent to
\[
\bigl(-\overline{\kappa(a)}+\overline{\kappa(ag)}+\overline{ag}-\overline{\kappa(ag)},\ z\bigr)=\bigl(\bar a-\overline{\kappa(a)}+\bar g,\ z\bigr),
\]
the same element. Hence $\Phi$ is a homomorphism $M_n\to Q$, and since $Q$ is abelian it factors through $M_n^{ab}$.

\emph{Step 4: $\Phi$ and $\Psi$ are inverse.} On the generators of $Q$: $\Phi\Psi(\bar g,0)=\Phi(g)=(\bar g,0)$ and $\Phi\Psi(0,z)=\Phi(x_H)=(\bar1-\overline{\kappa(1)},z)=(0,z)$. On the generators of $M_n^{ab}$: $\Psi\Phi(g)=g$, and by \eqref{eq:abx}
\[
\Psi\Phi(x_{Hg})=\Psi\bigl(\bar g-\overline{\kappa(g)},z\bigr)=g-\kappa(g)+x_H=x_{Hg}.
\]
Hence $\Phi$ is an isomorphism $M_n^{ab}\cong Q$. It sends $x_H$ to the generator $z$ of $\mathbb Z_n$, and \eqref{eq:abx} gives the image of $x_{Hg}$.
\end{proof}

Since isomorphic groups have isomorphic abelianizations, Proposition~\ref{prop:ab} can be used to show that the groups $M_n$ of two families are not isomorphic. Note also that in the coset-preserving case $g^{-1}\kappa(g)\in H$ for all $g$, so that $A_0$ is contained in the image of $H$ in $G^{ab}$: only elements coming from $H$ are lost in the abelianization.

\begin{example}\label{ex:abD4}
On $(D_4,\{1,r^2,s,r^2s\})$ with $n=3$ (Example~\ref{ex:D4}), the family $\kappa=\mathrm{id}$ gives $M_3^{ab}\cong\mathbb Z_2^2\times\mathbb Z_3$. For the eight families with $\rho$ of order $3$, the image of $r^{-2}\rho(r^2)=r^{-2}s$ is the image of $s$, so $A_0$ is generated by $s$ and $M_3^{ab}\cong\mathbb Z_2\times\mathbb Z_3\cong\mathbb Z_6$. Hence none of these eight groups is isomorphic to the one with trivial outputs. For Example~\ref{ex:Z9} we get $M_3^{ab}\cong\mathbb Z_9\times\mathbb Z_3$. Both values were confirmed by computing the Smith normal form of the relation matrix.
\end{example}

%=====================================================================
\section{Relators acting trivially, and the general case}\label{sec:collapse}
%=====================================================================

In Section~\ref{sec:power} the relations $x^n=1$ changed only the right factor. In this section we drop the condition $\kappa(g)\in Hg$ and ask what happens to $G$ and to the right factor for an arbitrary set $R$ of relators. In Subsection~\ref{subsec:trivial} we show that $G$ embeds in $M_R$ and meets the image of $F(X)$ trivially exactly when every relator acts trivially on $G$, and we compute the right factor in this case (Theorem~\ref{thm:trivialaction}). For the power relations this gives a presentation of the right factor $K_n$ even when the cosets are not preserved, and for $n=2$ it shows that $K_2$ is always a free product of copies of $C_2$. In Subsection~\ref{subsec:finite} we study when $K_n$ is finite for $n\ge3$: here $K_n$ is described by a polygon of groups, and it can be infinite, or finite and non-abelian. In Subsection~\ref{subsec:general} we treat relators that act non-trivially on $G$: we describe the part of $G$ that falls into the right factor, and, in the coset-preserving case, we determine the kernel of $G\to M_n$, which proves Theorem~\ref{thmB}.

\subsection{Relators that act trivially on $G$}\label{subsec:trivial}

Let $R\subseteq F(X)$ and let $M_R$ be as in Section~\ref{sec:descent}. Throughout this section we write $\bar G$ and $\bar K$ for the images of $G$ and $F(X)$ in $M_R$. Since every element of $M\cong G\bowtiel F(X)$ has the form $g\,w$, we have $M_R=\bar G\bar K$. We put $R\rt G=\{r\rt g: r\in R,\ g\in G\}$. Recall that $M_n$ is $M_R$ for $R=\{x^n:x\in X\}$.

\begin{theorem}\label{thm:trivialaction}
The following are equivalent:
\begin{enumerate}
\item[(i)] $\theta_r=\mathrm{id}_G$ for every $r\in R$;
\item[(ii)] the natural map $G\to M_R$ is injective and $\bar G\cap\bar K=1$.
\end{enumerate}
In this case $\bar K\cong F(X)/\ncl{R\rt G}$ and
\[
M_R\cong G\bowtiel F(X)/\ncl{R\rt G}.
\]
\end{theorem}

\begin{proof}
Recall that $\theta_r(g)=r\lt g$.

(ii)$\Rightarrow$(i). Let $r\in R$ and $g\in G$. Since $r=1$ in $M_R$, \eqref{eq:Lemma27} gives $g=r\,g=\theta_r(g)\,(r\rt g)$ in $M_R$, that is,
\[
\theta_r(g)^{-1}g=r\rt g .
\]
The left-hand side lies in $\bar G$ and the right-hand side, a word in the states, lies in $\bar K$. Since $\bar G\cap\bar K=1$, the element $\theta_r(g)^{-1}g$ of $G$ maps to $1$ in $M_R$, and since $G\to M_R$ is injective, $\theta_r(g)=g$.

(i)$\Rightarrow$(ii). Let $r\in R$ and $g\in G$. In $M$, \eqref{eq:Lemma27} and $\theta_r(g)=g$ give $r\,g=g\,(r\rt g)$, that is,
\[
r\rt g=g^{-1}r\,g\qquad\text{in } M .
\]
So every element of $R\rt G$ is a conjugate of an element of $R$, and conversely $R\subseteq R\rt G$ (take $g=1$). Hence $R$ and $R\rt G$ have the same normal closure in $M$, and $M_R=M_{R\rt G}$.

We check condition (i) of Proposition~\ref{prop:descent} for the set $R\rt G$. Let $r\in R$ and $g,a\in G$. By \eqref{eq:ax2} and $\theta_r=\mathrm{id}$,
\[
g\,a=r\lt(ga)=(r\lt g)\bigl((r\rt g)\lt a\bigr)=g\,\bigl((r\rt g)\lt a\bigr),
\]
so $(r\rt g)\lt a=a$. Also by \eqref{eq:ax2}, $(r\rt g)\rt a=r\rt(ga)$, which lies in $R\rt G$ and hence in its normal closure. Thus condition (i) holds, and Proposition~\ref{prop:descent} gives $M_R=M_{R\rt G}\cong G\bowtiel F(X)/\ncl{R\rt G}$, with every element written uniquely as $g\,w$. In particular $G$ embeds in $M_R$, and the image of $F(X)$ is $\bar K\cong F(X)/\ncl{R\rt G}$. Now let $m\in\bar G\cap\bar K$. As an element of $\bar G$, $m$ has a normal form $g\,w$ with $w=1$, the identity of the right factor; as an element of $\bar K$, it has a normal form $g\,w$ with $g=1$. Since the normal form is unique, both components are trivial, and $m=1$. This is (ii).
\end{proof}

Proposition~\ref{prop:descent} asks whether the free factor becomes $F(X)/\ncl R$; Theorem~\ref{thm:trivialaction} identifies the free factor whenever the relators act trivially. Theorem~\ref{thm:main} is the case of power relations in which $\ncl{R\rt G}=\ncl R$.

\begin{corollary}\label{cor:Kn}
Suppose that $\theta_x^n=\mathrm{id}$ for every $x\in X$. Then $M_n\cong G\bowtiel K_n$, where $K_n=F(X)/\ncl{\mathcal W_n}$ and $\mathcal W_n$ consists of the words
\[
w_{x,g}=x^n\rt g=x_{Ha\theta_x^{n-1}(g)}\cdots x_{Ha\theta_x(g)}\,x_{Hag}\qquad(x=x_{Ha}\in X,\ g\in G).
\]
Since $w_{x,1}=x^n$, the group $K_n$ is a quotient of $F(X)/\ncl{x^n:x\in X}=C_n*\cdots*C_n$. Moreover $\ncl{\mathcal W_n}=\ncl{x^n:x\in X}$, that is, $K_n=C_n*\cdots*C_n$ with the states as generators of the free factors, if and only if $\kappa(g)\in Hg$ for all $g$; in that case the hypothesis is equivalent to $\kappa^n=\mathrm{id}$ (Lemma~\ref{lem:cosetpres}).
\end{corollary}

\begin{proof}
Let $R=\{x^n:x\in X\}$. Since $w\mapsto\theta_w$ is a homomorphism $F(X)\to\mathrm{Sym}(G)$, $\theta_{x^n}=\theta_x^n=\mathrm{id}$, so Theorem~\ref{thm:trivialaction} applies and gives $M_n\cong G\bowtiel F(X)/\ncl{R\rt G}$. The set $R\rt G$ consists of the words $x^n\rt g$, and by \eqref{eq:wordaction} (see the proof of Theorem~\ref{thm:main}) these are the words $w_{x,g}$. So $R\rt G=\mathcal W_n$.

For the second statement, suppose first that $\kappa(g)\in Hg$ for all $g$. As in the proof of Theorem~\ref{thm:main}, all letters of $w_{x,g}$ are then equal to $x\rt g$, so $w_{x,g}=(x\rt g)^n$. Every state has the form $x\rt g$, so $\mathcal W_n=\{y^n:y\in X\}$, and $\ncl{\mathcal W_n}=\ncl{x^n:x\in X}$. Conversely, suppose that $\ncl{\mathcal W_n}=\ncl{x^n:x\in X}$. Then every $w_{x,g}$ is trivial in $K_X=C_n*\cdots*C_n$. Since it is a positive word of length $n$, Lemma~\ref{lem:positive} (with $B=X$) shows that all its letters are equal; in particular its last two letters give $Ha\,\theta_x(g)=Hag$ for $x=x_{Ha}$. As $a$ and $g$ are arbitrary, Lemma~\ref{lem:cosetpres} gives $\kappa(g)\in Hg$. In the coset-preserving case, the hypothesis $\theta_x^n=\mathrm{id}$ for all $x$ is equivalent to $\kappa^n=\mathrm{id}$ by the last statement of Lemma~\ref{lem:cosetpres}.
\end{proof}

\begin{example}[Triangle groups]\label{ex:triangle}
We use the family of \cite[Example~3.17]{A}. Let $G=\mathbb Z_8$, written additively, and $H=\{0,4\}$. There are four cosets $a+H$, $a\in\{0,1,2,3\}$, and we write $x_a$ for the corresponding state, so that $x_a\rt g=x_{a+g\bmod 4}$. Let $\kappa(g)=g$ for even $g$ and $\kappa(g)=g+2$ for odd $g$. Since $h+g$ has the same parity as $g$ for $h\in H$, we have $\kappa(h+g)=h+\kappa(g)$, so $\kappa$ defines an admissible family with $\rho=\mathrm{id}_H$, and $\theta_{x_a}(g)=\kappa(a+g)-\kappa(a)$. Let $\tau=(1\,3\,5\,7)$ be the permutation of $\mathbb Z_8$ that fixes the even elements and sends $g\mapsto g+2$ for odd $g$. If $a$ is even, then $\kappa(a)=a$ and $\kappa(a+g)=a+\kappa(g)$, so $\theta_{x_a}(g)=\kappa(g)=\tau(g)$. If $a$ is odd, then $\kappa(a)=a+2$, and $\kappa(a+g)$ equals $a+g$ for odd $g$ and $a+g+2$ for even $g$; so $\theta_{x_a}(g)=g-2$ for odd $g$ and $\theta_{x_a}(g)=g$ for even $g$, that is, $\theta_{x_a}=\tau^{-1}$. Thus
\[
\theta_{x_a}=\tau\ \ (a\text{ even}),\qquad \theta_{x_a}=\tau^{-1}\ \ (a\text{ odd}).
\] Here $\tau(g)-g\notin H$ for odd $g$, so $\kappa$ does not preserve the cosets, but $\theta_x^4=\mathrm{id}$ for every state. Take $n=4$. For even $g$, $\theta_{x_a}(g)=g$, so all letters of $w_{x_a,g}$ equal $x_{a+g}$ and $w_{x_a,g}=x_{a+g}^4$. For odd $g$ the elements $\theta_{x_a}^j(g)$, $j=0,1,2,3$, are $g,\,g\pm2,\,g\pm4,\,g\pm6$ (with the sign $+$ for even $a$ and $-$ for odd $a$). So the elements $a+\theta_{x_a}^j(g)$ are congruent modulo $4$ to $b,\,b+2,\,b,\,b+2$, where $b=a+g\bmod4$, and by \eqref{eq:wordaction} the letters of $w_{x_a,g}$ are the states $x_{a+\theta_{x_a}^j(g)}$ for $j=3,2,1,0$. Hence
\[
w_{x_a,g}=x_{b+2}\,x_b\,x_{b+2}\,x_b=(x_{b+2}x_b)^2 .
\]
Collecting all relators,
\[
K_4=\langle x_0,x_2\mid x_0^4,\ x_2^4,\ (x_0x_2)^2\rangle*\langle x_1,x_3\mid x_1^4,\ x_3^4,\ (x_1x_3)^2\rangle\cong\Delta*\Delta,
\]
where $\Delta=\langle a,b\mid a^4,b^4,(ab)^2\rangle$ is the infinite von Dyck group of type $(4,4,2)$, that is, the Euclidean wallpaper group $p4$. By Corollary~\ref{cor:Kn},
\[
M_4\cong\mathbb Z_8\bowtiel(\Delta*\Delta).
\]
Explicitly, write $\mathbb Z_8=\langle u\mid u^8\rangle$ with $u$ corresponding to $1$. Then $x_a\rt u=x_{a+1\bmod4}$, $\theta_{x_a}(1)=\tau(1)=3$ for even $a$ and $\theta_{x_a}(1)=\tau^{-1}(1)=7$ for odd $a$. As in Example~\ref{ex:Z6} it suffices to keep the relations with $g=u$, so
\[
M_4=\bigl\langle u,x_0,x_1,x_2,x_3\bigm| u^8,\ x_0u=u^3x_1,\ x_1u=u^7x_2,\ x_2u=u^3x_3,\ x_3u=u^7x_0,\ x_0^4,\ x_1^4,\ x_2^4,\ x_3^4\bigr\rangle .
\]
As a check, Proposition~\ref{prop:ab} gives $A_0=0$ and $M_4^{ab}\cong\mathbb Z_8\times\mathbb Z_4$, which agrees with the Smith normal form of the relation matrix.

\emph{Other families on the same pair.} By \cite[Theorem~2.11(d)]{A}, the pair $(\mathbb Z_8,\{0,4\})$ carries $1\cdot3!\cdot2^3=48$ bijective families. A computer check shows that exactly $16$ of them satisfy $\theta_x^4=\mathrm{id}$ for all states $x$; for these, Corollary~\ref{cor:Kn} gives $M_4\cong\mathbb Z_8\bowtiel K_4$. Up to renaming the states and automorphisms of $\mathbb Z_8$ (all of which preserve $H$), they fall into eight classes. In the table, a class is given by the exponents in the relations $x_au=u^{\theta_{x_a}(1)}x_{a+1}$, and the last column gives the number of families in the class.
\[
\begin{array}{c|c|c|c|c|c}
\theta_{x_0}(1),\dots,\theta_{x_3}(1) & \kappa(g)\in Hg & \text{automorphic} & K_4 & \Cov(\mathcal A) & \#\\ \hline
1,1,1,1 & \text{yes} & \kappa=\mathrm{id} & C_4*C_4*C_4*C_4 & \mathbb Z_4 & 1\\
5,5,5,5 & \text{yes} & \kappa(g)=5g & C_4*C_4*C_4*C_4 & \mathbb Z_4 & 1\\
1,1,5,5 & \text{yes} & \text{no} & C_4*C_4*C_4*C_4 & 1 & 4\\
1,5,1,5 & \text{yes} & \text{no} & C_4*C_4*C_4*C_4 & \mathbb Z_2 & 2\\ \hline
3,3,3,3 & \text{no} & \kappa(g)=3g & \Delta*\Delta & \mathbb Z_4 & 1\\
7,7,7,7 & \text{no} & \kappa(g)=7g & \Delta*\Delta & \mathbb Z_4 & 1\\
3,3,7,7 & \text{no} & \text{no} & \Delta*\Delta & 1 & 4\\
3,7,3,7 & \text{no} & \text{no (the family above)} & \Delta*\Delta & \mathbb Z_2 & 2
\end{array}
\]
For the eight coset-preserving families, $K_4=C_4*C_4*C_4*C_4$ by Theorem~\ref{thm:main}, and since $\rho=\mathrm{id}$ for all of them, Remark~\ref{rem:NL} gives $M_4\cong\mathbb Z_8\ast_{\mathbb Z_2}(\mathbb Z_2\times C_4)$. For each of the other eight families the relators of Corollary~\ref{cor:Kn} are the same as above, namely $x_i^4$, $(x_0x_2)^2$ and $(x_1x_3)^2$, so $K_4\cong\Delta*\Delta$ for all of them. Proposition~\ref{prop:ab} gives $A_0=0$ and hence $M_4^{ab}\cong\mathbb Z_8\times\mathbb Z_4$ for all $16$ families, so the abelianization does not separate the two halves of the table. They are nevertheless not isomorphic: an amalgamated free product of two finite groups is virtually free \cite{KPS}, and $\mathbb Z^2$ is not virtually free, so $\mathbb Z_8\ast_{\mathbb Z_2}(\mathbb Z_2\times C_4)$ contains no subgroup isomorphic to $\mathbb Z^2$, whereas $\Delta$ is the wallpaper group $p4$ (the orientation-preserving subgroup of the reflection group $p4m$ of the square tiling) and contains its translation subgroup $\mathbb Z^2$. Thus on this pair the families that do not preserve the cosets give genuinely different groups, and in both halves of the table the covering group distinguishes the automorphic families from the others.
\end{example}

For $n=2$ the group $K_2$ can always be described. We use the following equivalence relation on the states. Let $\sim$ be the equivalence relation on $X$ generated by
\[
x\rt g\ \sim\ x\rt\theta_x(g)\qquad(x\in X,\ g\in G),
\]
and let $\ell$ be the number of its classes. By \eqref{eq:wordaction}, the letters of $w_{x,g}$ are the states $x\rt\theta_x^{\,j}(g)$, $0\le j\le n-1$, and two consecutive letters $x\rt u$ and $x\rt\theta_x(u)$, with $u=\theta_x^{\,j}(g)$, are related by $\sim$. Hence all letters of each word $w_{x,g}$ lie in one class. Note that $\sim$ does not depend on $n$. In the coset-preserving case $x\rt\theta_x(g)=x\rt g$ by Lemma~\ref{lem:cosetpres}, so every class consists of a single state and $\ell=[G:H]$.

\begin{proposition}\label{prop:n2}
Suppose that $\theta_x^2=\mathrm{id}$ for every $x\in X$, and let $\ell$ be the number of classes of $\sim$. Then
\[
M_2\cong G\bowtiel(C_2*\cdots*C_2)\qquad(\ell\ \text{free factors}).
\]
\end{proposition}

\begin{proof}
By Corollary~\ref{cor:Kn}, $M_2\cong G\bowtiel K_2$ with $K_2=F(X)/\ncl{W_2}$. By \eqref{eq:wordaction} with $n=2$, the words in $W_2$ are
\[
w_{x,g}=\bigl(x\rt\theta_x(g)\bigr)\,\bigl(x\rt g\bigr)\qquad(x\in X,\ g\in G).
\]
For $g=1$ this is $x^2$, so every state has order dividing $2$ in $K_2$. Now let $u=x\rt\theta_x(g)$ and $v=x\rt g$. In $K_2$ we have $uv=1$ and $v^2=1$, hence $u=v^{-1}=v$. Thus any two states related by $x\rt g\sim x\rt\theta_x(g)$ are equal in $K_2$, and therefore all states in one class of $\sim$ are equal in $K_2$.

Choose one state in each class and let $z_1,\dots,z_\ell$ be these states. Let $K'=\langle z_1,\dots,z_\ell\mid z_1^2,\dots,z_\ell^2\rangle$, the free product of $\ell$ copies of $C_2$. The map $F(X)\to K'$ sending each state to the chosen state of its class sends every $w_{x,g}=uv$ to $z^2=1$, where $z$ corresponds to the common class of $u$ and $v$. So it induces a homomorphism $K_2\to K'$. Conversely, $z_j\mapsto z_j$ defines a homomorphism $K'\to K_2$, because $z_j^2\in W_2$. The two homomorphisms are inverse to each other on generators, since every state equals the chosen state of its class in $K_2$. Hence $K_2\cong K'$, which proves the statement.
\end{proof}

\begin{remark}
For every $n$, the same identification gives an epimorphism $K_n\to C_n*\cdots*C_n$ onto a free product of $\ell$ cyclic groups of order $n$, one for each class of $\sim$: each $w_{x,g}$ is a positive word of length $n$ whose letters lie in one class. For $n=2$ this map is an isomorphism, for $n\ge3$ in general it is not (Example~\ref{ex:triangle}, Table~\ref{tab:finiteK}).
\end{remark}

\subsection{Finiteness of the right factor}\label{subsec:finite}

We collect what can be said in general about the finiteness of $K_n$; note that $G\bowtiel K_n$ is finite if and only if $K_n$ is, when $G$ is finite. Recall the equivalence relation $\sim$ on the states and the number $\ell$ of its classes, defined before Proposition~\ref{prop:n2}.

\begin{table}[ht]
\centering
\begin{tabular}{lcl}
\toprule
$(G,H)$ & $n$ & $K_n$\\
\midrule
$(\mathbb Z_3^2,\ C_3)$ & 3 & $C_3\times C_3$\\
$(\mathbb Z_3^2,\ C_3)$ & 4 & $C_3\rtimes C_4$\\
$(D_4,\ C_2)$ & 3 & $A_4$\\
$(D_7,\ C_2)$ & 3 & $C_7\rtimes C_3$\\
$(D_4,\ C_2)$ & 4 & $(C_4\times C_2)*(C_4\times C_2)$\\
$(D_4,\ V_4)$ & 6 & $C_3\times(C_7\rtimes C_6)$, order $126$\\
$(A_4,\ C_3)$ & 3 & $A_4$\\
$(A_4,\ C_3)$ & 4 & $C_5\rtimes C_4$\\
$(A_4,\ C_2)$ & 4 & $(C_4\times C_2)^{*3}$\\
$(\mathbb Z_2^3,\ C_2^2)$ & 4 & $C_4\times C_2$\\
\bottomrule
\end{tabular}
\caption{Some non-coset-preserving families with $\theta_x^n=\mathrm{id}$ for which $K_n$ has finite non-cyclic free factors. The factors were found by Todd--Coxeter enumeration and identified by their order, element orders, centre and derived subgroup.}
\label{tab:finiteK}
\end{table}

The factor $K_n$ can be a finite non-cyclic group, so the construction produces finite Zappa--Sz\'ep products $G\bowtiel K$ with non-trivial right factors.

\begin{example}[A finite right factor]\label{ex:finiteK}
Let $G=\mathbb Z_3^2$, $H=0\times\mathbb Z_3$, and index the states by the first coordinate: $x_i\rt(g_1,g_2)=x_{i+g_1}$. Let $\psi\in\Aut(G)$, $\psi(i,j)=(j-i,-i)$; then $\psi^3=\mathrm{id}$, and we take the constant family $\theta_x=\psi$. It does not preserve the cosets, since $\psi(1,0)=(2,2)$. As $\psi^2(i,j)=(-j,i-j)$, the relators of Corollary~\ref{cor:Kn} for $n=3$ are
\[
w_{x_a,g}=x_{a-g_2}\,x_{a+g_2-g_1}\,x_{a+g_1}\qquad(a\in\mathbb Z_3,\ g=(g_1,g_2)).
\]
The three indices add up to $0$ modulo $3$, so each relator is either a cube $x_p^3$ or a word $x_px_qx_r$ with $\{p,q,r\}=\{0,1,2\}$; both cyclic orders occur. Hence
\[
K_3=\langle x_0,x_1,x_2\mid x_i^3,\ x_0x_1x_2,\ x_0x_2x_1\rangle\cong C_3\times C_3 ,
\]
since the last two relations give $x_1x_2=x_2x_1$ and $x_0=(x_1x_2)^{-1}$. Thus $M_3\cong\mathbb Z_3^2\bowtiel(C_3\times C_3)$ is a group of order $81$. Explicitly, let $e_1=(1,0)$ and $e_2=(0,1)$. Then $x_i\rt e_1=x_{i+1}$, $x_i\rt e_2=x_i$, $\psi(e_1)=(2,2)=e_1^2e_2^2$ and $\psi(e_2)=(1,0)=e_1$ (in multiplicative notation). As in Example~\ref{ex:Z6}, the relations of $\mathcal P$ in \eqref{eq:P} follow from those with $g\in\{e_1,e_2\}$, so
\[
M_3=\bigl\langle e_1,e_2,x_0,x_1,x_2\bigm| e_1^3,\ e_2^3,\ [e_1,e_2],\ x_ie_1=e_1^2e_2^2\,x_{i+1},\ x_ie_2=e_1\,x_i,\ x_i^3\ \ (i\in\mathbb Z_3)\bigr\rangle ,
\]
and Todd--Coxeter enumeration of this presentation confirms $|M_3|=81$.
\end{example}

\begin{lemma}\label{lem:cn}
Suppose that $\theta_x^n=\mathrm{id}$ for all $x\in X$ and $n\ge2$. If $K_n$ is finite, then $\ell=1$.
\end{lemma}

\begin{proof}
Let $X_1,\dots,X_{\ell}$ be the classes, and let $Q=\langle z_1,\dots,z_{\ell}\mid z_1^n,\dots,z_{\ell}^n\rangle$ be the free product of $\ell$ copies of $C_n$. Consider the map $F(X)\to Q$ that sends every state in $X_j$ to $z_j$. By \eqref{eq:wordaction}, the letters of $w_{x,g}$ are $x\rt\theta_x^{\,i}(g)$, $0\le i\le n-1$, and consecutive letters $x\rt u$ and $x\rt\theta_x(u)$, with $u=\theta_x^{\,i}(g)$, are related by $\sim$. So all letters of $w_{x,g}$ lie in one class $X_j$, and $w_{x,g}$ is sent to $z_j^n=1$. Hence the map induces a homomorphism $K_n\to Q$, which is onto because every $z_j$ is the image of a state. If $\ell\ge2$, then $Q$ is infinite: by the normal form theorem for free products the elements $(z_1z_2)^k$, $k\ge1$, are pairwise distinct. So $K_n$ is infinite.
\end{proof}

The HNN presentation of Proposition~\ref{prop:hnn}, in the form~\eqref{eq:hnnpower}, gives a uniform description of $M_n$ as an extension of a cyclic group.

\begin{proposition}\label{prop:polygon}
Let $\theta$ be any admissible family of bijections, let $T$ be a right transversal of $H$ with $1\in T$, and put $d_t=t\,\kappa(t)^{-1}$ for $t\in T$. The assignment $g\mapsto0$ $(g\in G)$, $y\mapsto1$, into $\mathbb Z_n\cong C_n$, defines an epimorphism $M_n\to C_n$ which splits, so $M_n\cong W\rtimes C_n$. Writing $g_i$ for the image of $y^igy^{-i}$, the kernel $W$ is the quotient of the free product of $n$ copies $G_0,\dots,G_{n-1}$ of $G$ (indices modulo $n$) by the relations
\begin{equation}\label{eq:polygon}
h_{i+1}=\rho(h)_i\quad(h\in H),\qquad (d_t)_i\,(d_t)_{i+1}\cdots(d_t)_{i+n-1}=1\quad(t\in T),
\end{equation}
and $y$ acts by $g_i\mapsto g_{i+1}$. In particular $|M_n|=n\,|W|$.
\end{proposition}

\begin{proof}
By \eqref{eq:hnnpower}, $M_n$ is generated by $G$ and $y$ with the relations of $G$, the relations $yhy^{-1}=\rho(h)$ $(h\in H)$ and $(d_ty)^n=1$ $(t\in T)$. For $t=1$ we have $d_1=\kappa(1)^{-1}=1$, so $y^n=1$ is among these relations.

\emph{The map to $C_n$.} Send every $g\in G$ to $0$ and $y$ to $1\in\mathbb Z_n$. The relations of $G$ and the relations $yhy^{-1}\rho(h)^{-1}$ are sent to $0$, and $(d_ty)^n$ is sent to $n\equiv0$. So this defines a homomorphism $M_n\to C_n$, which is onto because $y$ goes to a generator. Let $W$ be its kernel. Since $y^n=1$ in $M_n$, the assignment $1\mapsto y$ defines a homomorphism $C_n\to M_n$ that is a section of this map. So the extension splits, $\langle y\rangle\cong C_n$, $M_n=W\rtimes\langle y\rangle$, and $|M_n|=n|W|$.

\emph{A presentation of $W$.} We use the Reidemeister--Schreier method \cite[Ch.~II, \S4]{LS}, which gives a presentation of a subgroup of finite index from a presentation of the whole group and a set of coset representatives. Since $M_n/W\cong C_n$ is generated by the image of $y$, the right cosets of $W$ are $W,Wy,\dots,Wy^{n-1}$, and we take the representatives $1,y,\dots,y^{n-1}$.

\emph{Generators.} For a representative $y^i$ and a generator $a$ of $M_n$, the Schreier generator is $y^ia\,\overline{y^ia}^{\,-1}$, where $\overline{m}$ denotes the representative of the coset $Wm$. For $a=g\in G$ we have $g\in W$, so $Wy^ig=Wy^i$ (because $W$ is normal) and the Schreier generator is
\[
g_i:=y^i\,g\,y^{-i}\qquad(g\in G,\ 0\le i\le n-1).
\]
For $a=y$ we get $y^i\,y\,y^{-(i+1)}=1$ if $i<n-1$, and $y^{n-1}y=y^n$ if $i=n-1$. Since $y^n=1$ in $M_n$, this last generator is trivial. So $W$ is generated by the elements $g_i$. For each $i$ the map $g\mapsto g_i$ is a homomorphism, and we write $G_i=\{g_i:g\in G\}$ for the $i$-th copy of $G$. Since $y^n=1$, we may take the index $i$ modulo $n$: then $y\,g_i\,y^{-1}=y^{i+1}gy^{-(i+1)}=g_{i+1}$ for all $i$, including $i=n-1$.

\emph{Relations.} The relations of $W$ are the conjugates $y^i\,r\,y^{-i}$ $(0\le i\le n-1)$ of the defining relators $r$ of $M_n$, written in the generators $g_i$. We treat the three kinds of relators in turn.
\begin{itemize}
\item If $r$ is a relator of $G$, written as a word in elements of $G$, then $y^iry^{-i}$ is the same word in the corresponding elements $g_i$. So we get the relations of $G$ in the copy $G_i$.
\item For $r=yhy^{-1}\rho(h)^{-1}$ with $h\in H$, the relation $y^iry^{-i}=1$ reads $y^{i+1}hy^{-(i+1)}=y^i\rho(h)y^{-i}$, that is,
\[
h_{i+1}=\rho(h)_i .
\]
\item For $r=(d_ty)^n$ we insert $y^{-k}y^k$ between the factors and collect the powers of $y$ on the right:
\[
(d_ty)^n=d_t\,\bigl(yd_ty^{-1}\bigr)\bigl(y^2d_ty^{-2}\bigr)\cdots\bigl(y^{n-1}d_ty^{-(n-1)}\bigr)\,y^n=(d_t)_0(d_t)_1\cdots(d_t)_{n-1}\,y^n .
\]
Since $y^n=1$, the relation $(d_ty)^n=1$ becomes $(d_t)_0(d_t)_1\cdots(d_t)_{n-1}=1$. Conjugating by $y^i$ replaces every index $j$ by $i+j$, which gives the second family in~\eqref{eq:polygon}.
\end{itemize}
These are all the relations, so $W$ has the presentation~\eqref{eq:polygon}. Finally, we saw above that conjugation by $y$ sends $g_i$ to $g_{i+1}$.
\end{proof}

Without the second family of relations, \eqref{eq:polygon} is the colimit of a cycle of $n$ copies of $G$ in which consecutive copies are glued along $H$ and $\rho(H)$. For $n=3$ this is a triangle of groups with trivial face group in the sense of Gersten and Stallings \cite{St,CL}; at each vertex the two edge groups are $H$ and $\rho(H)$.

\begin{corollary}\label{cor:constant}
Let $\theta_x=\psi$ for all $x$, where $\psi\in\Aut(G)$ and $\psi^n=\mathrm{id}$. Then $g_i\mapsto\psi^i(g)$ defines an epimorphism $W\to G$, and $M_n$ maps onto $G\rtimes_\psi C_n$. In particular $|K_n|\ge n$.
\end{corollary}

\begin{proof}
Here $\kappa=\psi$, $\rho=\psi|_H$ and $d_t=t\,\psi(t)^{-1}$. Define a homomorphism from the free product of the copies $G_i$ to $G$ by $g_i\mapsto\psi^i(g)$; it is a homomorphism on each copy because $\psi^i$ is an automorphism, and it is compatible with taking indices modulo $n$ because $\psi^n=\mathrm{id}$. We check the relations \eqref{eq:polygon}. The first family is respected, since $h_{i+1}\mapsto\psi^{i+1}(h)$ and $\rho(h)_i\mapsto\psi^i(\psi(h))=\psi^{i+1}(h)$. For the second family,
\[
\prod_{j=0}^{n-1}\psi^{i+j}(d_t)=\psi^i\Bigl(\prod_{j=0}^{n-1}\psi^{j}(t)\,\psi^{j+1}(t)^{-1}\Bigr)=\psi^i\bigl(t\,\psi^n(t)^{-1}\bigr)=\psi^i(1)=1,
\]
since the product telescopes. So we get a homomorphism $W\to G$, which is onto because $G_0$ maps onto $G$. It is compatible with the actions of $y$ on $W$ and of the generator of $C_n$ on $G$ by $\psi$: $g_{i+1}\mapsto\psi^{i+1}(g)=\psi(\psi^i(g))$. Hence it extends to an epimorphism $M_n=W\rtimes C_n\to G\rtimes_\psi C_n$.

Finally, $\theta_x^n=\psi^n=\mathrm{id}$, so Corollary~\ref{cor:Kn} gives $M_n\cong G\bowtiel K_n$; thus $M_n=\bar G\bar K$ with $\bar K\cong K_n$. Let $f\colon M_n\to G\rtimes_\psi C_n$ be the epimorphism above. Then $G\rtimes_\psi C_n=f(\bar G)f(\bar K)=G\,f(\bar K)$, so $f(\bar K)$ meets each of the $n$ cosets of $G$ in $G\rtimes_\psi C_n$. Hence $|K_n|=|\bar K|\ge|f(\bar K)|\ge n$.
\end{proof}

\begin{remark}\label{rem:findata}
In Todd--Coxeter computations for constant families on $\mathbb Z_3^2$, $S_3$, $\mathbb Z_2^3$, $D_4$, $\mathbb Z_2\times\mathbb Z_4$, $A_4$ with $n\in\{3,4,6\}$ and $\psi$ not preserving the cosets, $K_n$ was finite only when $n$ is the order of $\psi$, and even then finiteness depends on the position of $H$ and $\psi(H)$. The angle of the underlying triangle of groups at each vertex is $2\pi$ divided by the girth of the coset graph of $H$ and $\rho(H)$ in $G$ \cite{St}. For $(\mathbb Z_3^2,C_3)$, with $G=H\times\psi(H)$, and for $(A_4,C_3)$ the angles are $\pi/2$ and $K_3$ is finite; for $(S_3,C_2)$ they are $\pi/3$ and $K_3$ is infinite. The angles do not decide finiteness, however, because the second family of relations in~\eqref{eq:polygon} is not redundant. For instance, let $G=\mathbb Z_3^2$, $H=0\times\mathbb Z_3$, $n=4$, and take the constant family $\theta_x=\psi$ with $\psi(i,j)=(j,-i)$, an automorphism of order $4$. Write $a_i,b_i$ for the copies of $(1,0),(0,1)$ in $G_i$. Since $\psi(0,1)=(1,0)$, the first family of relations in~\eqref{eq:polygon} reads $b_{i+1}=a_i$, so without the second family the group is generated by $a_0,\dots,a_3$ with the relations $a_i^3=1$ and $a_{i-1}a_i=a_ia_{i-1}$. This is the graph product of four copies of $C_3$ along a $4$-cycle, that is, $(C_3*C_3)\times(C_3*C_3)$, which is infinite. With the second family, Todd--Coxeter enumeration gives $|W|=27$, so $|M_4|=108$ and $K_4$ has order $12$ (Table~\ref{tab:finiteK}). Similarly, in Example~\ref{ex:D14} the second family turns the infinite colimit of a hyperbolic triangle into a group $W$ of order $98$. This prevents a direct application of \cite{St}.
\end{remark}

\begin{example}[A hyperbolic triangle with finite $K_3$]\label{ex:D14}
Let $G=D_7=\langle r,s\mid r^7,\,s^2,\,(rs)^2\rangle$ be the dihedral group of order $14$, $H=\langle s\rangle$, and let $\psi\in\Aut(G)$ be given by $\psi(r)=r^2$, $\psi(s)=sr$. Then $\psi^3=\mathrm{id}$, and we take the constant family $\theta_x=\psi$ and $n=3$; it does not preserve the cosets, since $\psi(s)\notin H$. Write $x_c=x_{Hr^c}$ for $c\in\mathbb Z_7$. Since $Hr^c\,r^b=Hr^{c+b}$ and $Hr^c\,sr^b=Hr^{b-c}$, and $\psi^2(r^b)=r^{4b}$, $\psi^2(sr^b)=sr^{3+4b}$, the relators of Corollary~\ref{cor:Kn} are
\[
w_{x_a,r^b}=x_{a+4b}\,x_{a+2b}\,x_{a+b},\qquad
w_{x_a,sr^b}=x_{3+4b-a}\,x_{1+2b-a}\,x_{b-a}.
\]
Both families consist of the words $x_{c+3u}\,x_{c+u}\,x_c$ with $c,u\in\mathbb Z_7$ (put $c=a+b$, $u=b$, respectively $c=b-a$, $u=b+1$), so
\[
K_3=\bigl\langle x_0,\dots,x_6 \bigm| x_{c+3u}\,x_{c+u}\,x_c\ \ (c,u\in\mathbb Z_7)\bigr\rangle ,
\]
where $u=0$ gives the cubes. Write $C_7\rtimes C_3$ as $\mathbb Z_7\times\mathbb Z_3$ with $(v,t)(w,t')=(2^{t'}v+w,\,t+t')$. Since $(v_1,1)(v_2,1)(v_3,1)=(4v_1+2v_2+v_3,\,0)$ and $4(c+3u)+2(c+u)+c=7c+14u=0$, the assignment $x_c\mapsto(c,1)$ defines an epimorphism $K_3\to C_7\rtimes C_3$. Todd--Coxeter enumeration gives $|K_3|=21$, so
\[
K_3\cong C_7\rtimes C_3,\qquad
M_3\cong D_7\bowtiel(C_7\rtimes C_3)\cong(C_7\times C_7)\rtimes C_6 ,
\]
a group of order $294$; the kernel $W$ of Proposition~\ref{prop:polygon} has order $98$. Explicitly, $x_c\rt r=x_{c+1}$ and $x_c\rt s=x_{-c}$, since $Hr^cs=Hs\,r^{-c}=Hr^{-c}$; as in Example~\ref{ex:Z6} the relations with $g\in\{r,s\}$ suffice, so
\[
M_3=\bigl\langle r,s,x_0,\dots,x_6\bigm| r^7,\ s^2,\ (rs)^2,\ x_cr=r^2x_{c+1},\ x_cs=sr\,x_{-c},\ x_c^3\ \ (c\in\mathbb Z_7)\bigr\rangle ,
\]
and Todd--Coxeter enumeration of this presentation gives $|M_3|=294$.

On the other hand, $H\cap\psi(H)=1$, $\langle H,\psi(H)\rangle=G$, and $s\cdot sr=r$ has order $7$, so the coset graph of $H$ and $\psi(H)$ has girth $14$ and the triangle of groups underlying~\eqref{eq:polygon} has all three angles equal to $\pi/7$. It is hyperbolic, so by \cite{St} the copies of $G$ embed in its colimit; the colimit is infinite, since $\langle G,y\mid ysy^{-1}=sr,\ y^3\rangle$, the split extension of the colimit by $C_3$, has a subgroup of index $9$ with abelianization $\mathbb Z\times C_2\times C_7$. Thus the second family of relations in~\eqref{eq:polygon} makes the group finite. The same happens for a Euclidean triangle: for a constant family on $C_7\rtimes C_3$ with $|H|=3$ the angles are $\pi/3$ and again $K_3\cong C_7\rtimes C_3$. These statements were checked by computer.
\end{example}

\subsection{The general case}\label{subsec:general}

When some $\theta_r$ is not the identity, Theorem~\ref{thm:trivialaction} shows that $G$ fails to embed in $M_R$ or meets $\bar K$ non-trivially. In this subsection we describe what happens. Proposition~\ref{prop:index} attaches to $R$ a subgroup $S$ of $G$, defined directly from the output maps, and shows that $S$ is exactly the part of $G$ that falls into $\bar K$; in particular, the kernel of $G\to M_R$ lies in the largest normal subgroup of $G$ contained in $S$. For the power relations in the coset-preserving case, Theorem~\ref{thm:cp} determines this kernel exactly, which proves Theorem~\ref{thmB}. The examples at the end of the subsection show that the kernel can be larger than one might expect (Example~\ref{ex:NneL}), that all of the non-automorphic structure can disappear (Example~\ref{ex:collapse}), and that $G$ can embed in $M_R$ while still meeting $\bar K$ (Example~\ref{ex:Z8n2}).

\begin{proposition}\label{prop:index}
Let $S$ be the smallest subgroup of $G$ that contains $g^{-1}\theta_r(g)$ for all $r\in R$ and $g\in G$ and satisfies $\theta_x^{\pm1}(S)\subseteq S$ for every $x\in X$. Then:
\begin{enumerate}
\item[(a)] the preimage of $\bar G\cap\bar K$ in $G$ is $S$; in particular $M_R/\bar K\cong G/S$ as $G$-sets, and $[M_R:\bar K]=[G:S]$;
\item[(b)] the kernel of $G\to M_R$ is contained in $\core_G(S)$;
\item[(c)] $S=1$ if and only if $\theta_r=\mathrm{id}$ for all $r\in R$.
\end{enumerate}
\end{proposition}

\begin{proof}
(a) Let $Y=\{g\in G: g\bar K=\bar K\}$; this is the preimage of $\bar G\cap\bar K$ in $G$, and it is a subgroup. Since $M_R=\bar G\bar K$, every left coset of $\bar K$ in $M_R$ has the form $g\bar K$ with $g\in G$, and
\[
g\bar K=g'\bar K\iff g^{-1}g'\in Y .
\]
\emph{Step 1: $S\subseteq Y$.} By \eqref{eq:Lemma27}, for every $w\in F(X)$ we have $w\,g=\theta_w(g)\,(w\rt g)$ in $M_R$, and $w\rt g\in\bar K$; hence
\begin{equation}\label{eq:cosetaction}
w\,g\bar K=\theta_w(g)\,\bar K\qquad(w\in F(X),\ g\in G).
\end{equation}
For $r\in R$ we have $r=1$ in $M_R$, so \eqref{eq:cosetaction} gives $g\bar K=\theta_r(g)\bar K$, that is, $g^{-1}\theta_r(g)\in Y$. Next let $t\in Y$ and $x\in X$. Then $t\bar K=\bar K$, and since $x^{\pm1}\in\bar K$, \eqref{eq:cosetaction} gives $\theta_x^{\pm1}(t)\bar K=x^{\pm1}t\bar K=x^{\pm1}\bar K=\bar K$, so $\theta_x^{\pm1}(t)\in Y$. Thus $Y$ is a subgroup containing the elements $g^{-1}\theta_r(g)$ and invariant under all $\theta_x^{\pm1}$. Since $S$ is the smallest such subgroup, $S\subseteq Y$.

\emph{Step 2: $Y\subseteq S$.} We let $M_R$ act on the set $G/S$ of left cosets of $S$: an element $g\in G$ acts by $aS\mapsto gaS$, and a state $x$ acts by $aS\mapsto\theta_x(a)S$. The action of $x$ is well defined: for $s\in S$ the cocycle rule gives $\theta_x(as)=\theta_x(a)\,\theta_{x\rt a}(s)$, and $\theta_{x\rt a}(s)\in S$. In the same way $aS\mapsto\theta_x^{-1}(a)S$ is well defined, because $\theta_{x^{-1}}(as)=\theta_{x^{-1}}(a)\,\theta_{x^{-1}\rt a}(s)$ and $\theta_{x^{-1}\rt a}$ is the inverse of an output map; this map is inverse to the action of $x$, so each state acts by a permutation of $G/S$. We check that the defining relations of $M_R$ act trivially. The relations of $G$ hold because $G$ acts by left multiplication. For a mixed relation $x\,g=\theta_x(g)\,(x\rt g)$, the left-hand side sends $aS$ first to $gaS$ and then to $\theta_x(ga)S$; the right-hand side sends $aS$ first to $\theta_{x\rt g}(a)S$ and then to $\theta_x(g)\theta_{x\rt g}(a)S=\theta_x(ga)S$, by the cocycle rule. A word $r\in R$ acts by $aS\mapsto\theta_r(a)S$, and $\theta_r(a)S=aS$ because $a^{-1}\theta_r(a)\in S$. So $M_R$ acts on $G/S$.

Every state fixes the point $S$, since $\theta_x(1)=1$; hence the subgroup $\bar K$, which is generated by the states, fixes $S$. Now let $t\in Y$. Then the image of $t$ lies in $\bar K$, so $tS=t\cdot S=S$, and $t\in S$. Thus $Y\subseteq S$, and $Y=S$.

By the displayed equivalence, $g\bar K\mapsto gS$ is a well defined bijection from $M_R/\bar K$ to $G/S$, and it commutes with the left action of $G$. Hence $M_R/\bar K\cong G/S$ as $G$-sets, and $[M_R:\bar K]=[G:S]$.

(b) Let $g$ lie in the kernel of $G\to M_R$. Then the image of $g$ is $1\in\bar K$, so $g\in Y=S$. The kernel is a normal subgroup of $G$ contained in $S$, hence it is contained in $\core_G(S)$, the largest normal subgroup of $G$ contained in $S$.

(c) If $\theta_r=\mathrm{id}$ for all $r\in R$, then all elements $g^{-1}\theta_r(g)$ are trivial, and the trivial subgroup is invariant under all $\theta_x^{\pm1}$; so $S=1$. Conversely, if $S=1$, then $g^{-1}\theta_r(g)=1$ for all $r$ and $g$, that is, $\theta_r=\mathrm{id}$.
\end{proof}

In the coset-preserving case the kernel can be determined completely.

\begin{theorem}\label{thm:cp}
Let $G$ be finite, assume that $\kappa(g)\in Hg$ for all $g\in G$, and write $\kappa(t)=c_t\,t$ with $c_t\in H$ for $t$ in a right transversal $T$ with $1\in T$. Put $\nu(c)=\rho^{n-1}(c)\cdots\rho(c)\,c$. Let $N$ be the smallest normal subgroup of $G$ such that
\begin{enumerate}
\item[(i)] $\rho^n(h)h^{-1}\in N$ for all $h\in H$;
\item[(ii)] $\nu(c_t)\in N$ for all $t\in T$;
\item[(iii)] $\rho(N\cap H)\subseteq N$.
\end{enumerate}
Then the kernel of $G\to M_n$ is $N$, and
\[
M_n\cong (G/N)\bowtiel(C_n*\cdots*C_n)\qquad\bigl([G:HN]\ \text{free factors}\bigr).
\]
More precisely, $M_n$ is the group of Theorem~\ref{thm:main} for $\bar G=G/N$, $\bar H=HN/N$ and $\bar\kappa(\bar h\bar t)=\bar\rho(\bar h)\,\bar t$.
\end{theorem}

\begin{proof}
\emph{Preliminaries.} By Lemma~\ref{lem:cosetpres}, $\rho(H)\subseteq H$; since $\kappa$ is injective, so is $\rho\colon H\to H$, and as $H$ is finite, $\rho\in\Aut(H)$. The group $G$ itself satisfies (i)--(iii), and the intersection of normal subgroups satisfying (i)--(iii) again satisfies them; so $N$ is well defined. Finally, in the coset-preserving case $\kappa(t)=c_tt$, so $t\kappa(t)^{-1}=c_t^{-1}$, and $c_1=1$.

\emph{Step 1: $M_n$ as a pushout.} By \eqref{eq:hnnpower},
\[
M_n=\bigl\langle G,y\bigm| yhy^{-1}=\rho(h)\ (h\in H),\ (c_t^{-1}y)^n=1\ (t\in T)\bigr\rangle .
\]
Apart from the relations of $G$, all relations involve only $y$ and elements of $H$. Hence $M_n$ is obtained from $G$ and the group
\[
P=\bigl\langle H,y\bigm| \text{relations of }H,\ yhy^{-1}=\rho(h)\ (h\in H),\ (c_t^{-1}y)^n\ (t\in T)\bigr\rangle
\]
by identifying the two copies of $H$; that is, $M_n$ is the pushout of $G\hookleftarrow H\xrightarrow{\pi}P$, where $\pi$ is the natural map. We determine $P$. The first two families of relations define $H\rtimes_\rho\mathbb Z$, and there, using $y\,c^{-1}y^{-1}=\rho(c)^{-1}$ repeatedly,
\[
\begin{aligned}
(c^{-1}y)^n&=c^{-1}\bigl(y c^{-1}y^{-1}\bigr)\bigl(y^2c^{-1}y^{-2}\bigr)\cdots\bigl(y^{n-1}c^{-1}y^{-(n-1)}\bigr)\,y^n\\
&=c^{-1}\rho(c)^{-1}\cdots\rho^{n-1}(c)^{-1}y^n=\nu(c)^{-1}y^n .
\end{aligned}
\]
For $t=1$ this gives the relation $y^n=1$ in $P$. Then the remaining relations become $\nu(c_t)=1$, and $y^n=1$ also gives $h=y^nhy^{-n}=\rho^n(h)$, that is, $\rho^n(h)h^{-1}=1$. Hence $P$ is the quotient of $H\rtimes_\rho\mathbb Z$ by $y^n$ and by the elements in (i) and (ii). Killing elements of $H$ in $H\rtimes_\rho\mathbb Z$ kills their normal closure, which is the smallest normal subgroup of $H$ that contains them and is invariant under conjugation by $y$, that is, under $\rho$. Therefore $P\cong(H/N_0)\rtimes C_n$, where $N_0=\ker\pi$ is the smallest normal $\rho$-invariant subgroup of $H$ containing the elements in (i) and (ii).

\emph{Step 2: $N\subseteq\ker(G\to M_n)$.} Let $J_G$, $J_H$ and $J_P$ be the kernels of the maps from $G$, $H$ and $P$ to $M_n$. The map $H\to M_n$ factors both as $H\subseteq G\to M_n$ and as $H\xrightarrow{\pi}P\to M_n$, so $J_H=J_G\cap H=\pi^{-1}(J_P)\supseteq\ker\pi=N_0$. In particular $J_G$ contains the elements in (i) and (ii). Moreover $J_H$ is $\rho$-invariant: if $h\in J_H$, then $\pi(h)\in J_P$, and $\pi(\rho(h))=y\,\pi(h)\,y^{-1}\in J_P$ because $J_P$ is normal in $P$; so $\rho(h)\in J_H$. Thus $\rho(J_G\cap H)\subseteq J_G$, and the normal subgroup $J_G$ satisfies (i)--(iii). Since $N$ is the smallest such subgroup, $N\subseteq J_G$.

\emph{Step 3: $\ker(G\to M_n)\subseteq N$.} Put $N_H=N\cap H$. It is normal in $H$, it is $\rho$-invariant by (iii), and it contains the elements in (i) and (ii), which lie in $H$; hence $N_0\subseteq N_H$. Since $\rho(N_H)\subseteq N_H$ and $\rho$ is bijective on the finite group $H$, $\rho$ induces an automorphism $\bar\rho$ of $H/N_H$, and $\bar\rho^n=\mathrm{id}$ by (i). The map $H/N_H\to G/N$ is injective, because $N\cap H=N_H$, and $H/N_H$ embeds in $(H/N_H)\rtimes_{\bar\rho}C_n$. So we can form the amalgamated free product
\[
Q=(G/N)\ast_{H/N_H}\bigl((H/N_H)\rtimes_{\bar\rho}C_n\bigr),
\]
in which both factors embed \cite[Ch.~IV, \S2]{LS}. Send $G$ to $G/N\subseteq Q$ and $y$ to the generator of $C_n$. The relations of $M_n$ hold in $Q$: the relations of $G$ clearly; $yhy^{-1}=\rho(h)$ holds in the semidirect product; and $(c_t^{-1}y)^n=\nu(c_t)^{-1}y^n=1$, because $\nu(c_t)\in N_H$ by (ii) and $y^n=1$. So we get a homomorphism $M_n\to Q$. The composite $G\to M_n\to Q$ is the projection $G\to G/N\subseteq Q$, whose kernel is $N$. Hence $J_G\subseteq N$.

\emph{Step 4: the structure of $M_n$.} By Steps 2 and 3, $J_G=N$ and $J_H=N_H$. The homomorphism $M_n\to Q$ of Step 3 has an inverse: $G/N\to M_n$ is well defined because $N=J_G$, the map $(H/N_H)\rtimes C_n\to M_n$ sending $\bar h$ to $h$ and the generator to $y$ is well defined because $N_H=J_H$, $y^n=1$ and $yhy^{-1}=\rho(h)$ in $M_n$, and the two maps agree on $H/N_H$. The two homomorphisms are inverse on generators, so $M_n\cong Q$.

Now put $\bar G=G/N$ and $\bar H=HN/N\cong H/N_H$, choose a right transversal $\bar T$ of $\bar H$ in $\bar G$ with $1\in\bar T$, and define $\bar\kappa(\bar h\bar t)=\bar\rho(\bar h)\,\bar t$. This map satisfies \eqref{eq:kappa}, preserves the cosets of $\bar H$, has all $\bar c_t=1$, and $\bar\kappa^n=\mathrm{id}$ because $\bar\rho^n=\mathrm{id}$. By \eqref{eq:hnnpower} for this family, the relators $(\bar c_t^{-1}y)^n$ are all equal to $y^n$, so the group it defines is $\langle\bar G,y\mid y\bar hy^{-1}=\bar\rho(\bar h),\ y^n\rangle=\bar G\ast_{\bar H}(\bar H\rtimes_{\bar\rho}C_n)=Q$. By Theorem~\ref{thm:main}, $Q\cong\bar G\bowtiel(C_n*\cdots*C_n)$, with one factor for each right coset of $\bar H$ in $\bar G$, that is, $[\bar G:\bar H]=[G:HN]$ factors.
\end{proof}

\begin{remark}\label{rem:NL}
Let $L$ be the normal closure in $G$ of the elements $\kappa^n(g)g^{-1}$. As in the proof of Theorem~\ref{thm:count}, $\kappa^n(ht)=\rho^n(h)\,\nu(c_t)\,t$, so $\kappa^n(ht)(ht)^{-1}=\bigl(\rho^n(h)h^{-1}\bigr)\bigl(h\,\nu(c_t)h^{-1}\bigr)$, and $L$ is the normal closure of the elements in conditions (i) and (ii) of Theorem~\ref{thm:cp}. Thus $L\subseteq N$, with equality if and only if $\rho(L\cap H)\subseteq L$. In small cases condition (iii) of Theorem~\ref{thm:cp} is not visible: for all $3712$ coset-preserving families on the groups $\mathbb Z_4,\mathbb Z_6,\mathbb Z_8,\mathbb Z_9,\mathbb Z_2\times\mathbb Z_4,\mathbb Z_2^3,\mathbb Z_3^2,S_3,D_4,A_4$ with $n\in\{2,3,4,6\}$, a computer search gives $N=L$. Nevertheless the condition cannot be omitted in general; the first example we found is on $S_4$ (Example~\ref{ex:NneL}). Theorem~\ref{thm:cp} also gives a second proof of Theorem~\ref{thm:main}: if $\kappa^n=\mathrm{id}$, then $N=1$ and $M_n=G\ast_H(H\rtimes_\rho C_n)$.
\end{remark}

\begin{remark}\label{rem:SN}
Theorem~\ref{thm:cp} determines $M_n$ and the kernel $N$, but it does not say how the image $\bar K$ of the original free factor lies in $M_n$. By Proposition~\ref{prop:hnn}, the states are $x_{Ht}=\kappa(t)^{-1}y\,t=t^{-1}c_t^{-1}y\,t$, whereas the free factor in Theorem~\ref{thm:cp} is generated by the elements $\bar t^{-1}y\,\bar t$, the states of the family $\bar\kappa$ (for which all $\bar c_t=1$). The two generating sets agree when all $c_t$ lie in $N$, but not in general.

Whether $\bar G\cap\bar K=1$ can be decided with Proposition~\ref{prop:index}. The preimage of $\bar G\cap\bar K$ in $G$ is $S$, and the kernel $N$ of $G\to M_n$ is contained in $S$; hence $\bar G\cap\bar K\cong S/N$, and $\bar G\cap\bar K=1$ if and only if $S=N$. The subgroup $S$ is generated, under the maps $\theta_x^{\pm1}$, by the elements $g^{-1}\theta_x^n(g)$, and these lie in $N$: by the definition of $L$ in Remark~\ref{rem:NL}, $\kappa^n(b)\in Lb$ for every $b\in G$, so by \eqref{eq:thetapower}, for $x=x_{Ha}$,
\[
\theta_x^n(g)=\kappa^n(a)^{-1}\kappa^n(ag)\in(La)^{-1}L\,ag=a^{-1}La\,g=Lg ,
\]
since $L$ is normal; thus $g^{-1}\theta_x^n(g)\in L\subseteq N$. Consequently, if $\theta_x^{\pm1}(N)\subseteq N$ for all $x\in X$, then $N$ is one of the subgroups in the definition of $S$, so $S\subseteq N$ and $S=N$; conversely, if $S=N$, then $N$ is invariant under all $\theta_x^{\pm1}$ by the definition of $S$. So $S=N$ if and only if $\theta_x^{\pm1}(N)\subseteq N$ for all $x\in X$.

As with condition (iii) in Remark~\ref{rem:NL}, this condition is not visible in small cases: it holds for all $3712$ families considered there. It fails in general, however: a computer search found coset-preserving families with $S\ne N$ on $S_4$, $D_6$ and $\mathbb Z_2\times D_4$ with $n\in\{2,3,4\}$, for instance on $S_4$ with $|H|=4$ and $n=2$, where $|N|=4$ and $|S|\in\{8,24\}$. For such families Theorem~\ref{thm:cp} still gives $M_n\cong(G/N)\bowtiel(C_n*\cdots*C_n)$ with kernel $N$, but $G/N$ meets the image of the original free factor. We do not know a characterization of the families with $S=N$ in terms of $\kappa$ (Problem~\ref{prob:SN}).
\end{remark}

The following three examples show that the results of this subsection are sharp. Example~\ref{ex:NneL} shows that condition (iii) of Theorem~\ref{thm:cp}, and hence of Theorem~\ref{thmB}, cannot be dropped: without it one would predict the wrong kernel. Example~\ref{ex:collapse} shows how much can be lost when the condition $\kappa^n=\mathrm{id}$ of Theorem~\ref{thmA} fails: the family of Example~\ref{ex:Z6}, whose output maps are not homomorphisms, collapses to a family with trivial output maps. Example~\ref{ex:Z8n2} shows that the two parts of condition (ii) in Theorem~\ref{thm:trivialaction} are independent, since $G$ can embed in $M_R$ and still meet $\bar K$, and that the bound $\core_G(S)$ for the kernel in Proposition~\ref{prop:index}(b) can be strict.

\begin{example}[$N\neq L$]\label{ex:NneL}
Let $G=S_4$, acting on $\{0,1,2,3\}$, and let $H=D_4=\langle r,s\rangle$ with $r=(0\,1\,2\,3)$ and $s=(1\,3)$; take $T=\{1,(2\,3),(1\,2)\}$. Let $\rho\in\Aut(H)$ be given by $\rho(r)=r^{-1}$ and $\rho(s)=rs=(0\,1)(2\,3)$. Then $\rho(rs)=s$, so $\rho^2=\mathrm{id}$; $\rho$ is an outer automorphism of $D_4$ which interchanges its two Klein four-subgroups. Put $c_{(2\,3)}=1$ and $c_{(1\,2)}=s$, and take $n=4$. Then condition (i) of Theorem~\ref{thm:cp} gives nothing, since $\rho^4=\mathrm{id}$, and
\[
\nu(s)=\rho^3(s)\rho^2(s)\rho(s)\,s=(rs\cdot s)(rs\cdot s)=r^2=(0\,2)(1\,3),
\]
so $L$ is the normal Klein four-group $V=\{1,(0\,1)(2\,3),(0\,2)(1\,3),(0\,3)(1\,2)\}$ of $S_4$. But $L\cap H=V$ and $\rho\bigl((0\,1)(2\,3)\bigr)=\rho(rs)=s=(1\,3)\notin V$. Condition (iii) of Theorem~\ref{thm:cp} forces the transposition $(1\,3)$ into $N$, so $N=S_4$, and Theorem~\ref{thm:cp} gives
\[
M_4\cong C_4 .
\]
So the whole of $S_4$ collapses, although $S_4/L\cong S_3$.
\end{example}

\begin{example}[Collapse]\label{ex:collapse}
In Example~\ref{ex:Z6} take $n=3$, that is, consider
\[
M_3=\bigl\langle u,x_0,x_1,x_2\bigm| u^6,\ x_0u=u\,x_1,\ x_1u=u^4x_2,\ x_2u=u^4x_0,\ x_0^3,\ x_1^3,\ x_2^3\bigr\rangle .
\] The output maps are involutions, so $\kappa^3=\kappa$ and $L$ is generated by $\kappa(2)-2=3$; thus $L=H=\{0,3\}$; it is $\rho$-invariant, so $N=L=S$. Theorem~\ref{thm:cp} gives $G/N\cong\mathbb Z_3$, $HN=H$, and trivial outputs, so
\[
M_3\cong\mathbb Z_3\bowtiel(C_3*C_3*C_3)=(C_3*C_3*C_3)\rtimes\mathbb Z_3,
\]
where $\mathbb Z_3$ permutes the three free factors cyclically. The non-automorphic structure disappears completely. As a check, Proposition~\ref{prop:ab} gives $A_0=\langle 3(\kappa(2)-2)\rangle=\langle 3\rangle$ and $M_3^{ab}\cong\mathbb Z_3\times\mathbb Z_3$, which is indeed the abelianization of $(C_3*C_3*C_3)\rtimes\mathbb Z_3$. This agrees with Table~\ref{tab:counts}: on $(\mathbb Z_6,\mathbb Z_2)$ the only family with $n=3$ is the trivial one.
\end{example}

\begin{example}[$G$ embeds but meets $\bar K$]\label{ex:Z8n2}
In Example~\ref{ex:triangle} take $n=2$, that is, consider
\[
M_2=\bigl\langle u,x_0,x_1,x_2,x_3\bigm| u^8,\ x_0u=u^3x_1,\ x_1u=u^7x_2,\ x_2u=u^3x_3,\ x_3u=u^7x_0,\ x_0^2,\ x_1^2,\ x_2^2,\ x_3^2\bigr\rangle .
\] Now $\theta_x^2=\tau^{\pm2}$ is not the identity: it adds $4$ to the odd elements. Hence $g^{-1}\theta_x^2(g)\in\{0,4\}$, and $S=\{0,4\}=H$, which is $\theta$-invariant. Let $k\in\mathbb Z_8$ be odd and $b=a+k\bmod 4$. By \eqref{eq:wordaction}, $x_a^2\rt k=x_{a+\theta_{x_a}(k)}\,x_{a+k}=x_{b+2}x_b$, since $\theta_{x_a}(k)=k\pm2$, and $x_a^2\lt k=\theta_{x_a}^2(k)=k+4$. So, writing $u^k$ for $k\in\mathbb Z_8$, \eqref{eq:Lemma27} gives in $M_2$
\[
u^k=x_a^2\,u^k=u^{k+4}\,x_{b+2}x_b,\qquad\text{that is,}\qquad x_{b+2}\,x_b=u^{-4}=u^4\quad(b=0,1,2,3).
\]
Thus the element $u^4$, that is $4\in\mathbb Z_8$, lies in $\bar G\cap\bar K$, in accordance with Proposition~\ref{prop:index}. Nevertheless $G$ embeds in $M_2$. Composing permutations as functions, the assignment
\[
u\mapsto(0\,1\,2\,3\,4\,5\,6\,7),\quad x_0\mapsto(2\,6)(3\,7),\quad x_1\mapsto(0\,6)(1\,3)(2\,4)(5\,7),
\]
\[
x_2\mapsto(0\,4)(1\,5),\quad x_3\mapsto(0\,2)(1\,7)(3\,5)(4\,6)
\]
respects all defining relations of $M_2$; for instance, the images of $x_0u$ and $u^3x_1$ coincide, and the images of the states are involutions. A direct computation checks the remaining relations. The image of $u$ has order $8$. So the kernel of $G\to M_2$ is trivial, whereas $\core_G(S)=\{0,4\}$; Theorem~\ref{thm:cp} does not apply here, since $\kappa$ does not preserve the cosets. In particular, injectivity of $G\to M_R$ alone does not imply condition (i) of Theorem~\ref{thm:trivialaction}.
\end{example}

%=====================================================================
\section{Commutation relations}\label{sec:comm}
%=====================================================================

In Sections~\ref{sec:power} and~\ref{sec:collapse} the right factor was a free product, or a quotient of a free product, of cyclic groups. To obtain abelian right factors, and in particular the finite abelian groups with all generators of the same order that motivated this work, we now let the states commute. A commutation relation $[x,y]=1$ acts trivially on $G$ exactly when $\theta_x$ and $\theta_y$ commute, and the action of $G$ then carries it to commutation relations between other pairs of states. Theorem~\ref{thm:comm} determines when adding a set of such relations keeps $G$ intact and gives a right-angled Artin group as right factor, and Corollary~\ref{cor:abelian} treats the case where all states commute. In Subsection~\ref{subsec:abelian} we combine commutators with power relations and linear relations among the states, and obtain finite abelian right factors (Theorem~\ref{thmD}); every homocyclic group of rank at least $2$, in particular every elementary abelian group of rank at least $2$, arises in this way.

Let $E$ be a set of unordered pairs $\{x,y\}$ of distinct states, and $R_E=\{[x,y]:\{x,y\}\in E\}$, where $[x,y]=xyx^{-1}y^{-1}$. The group $G$ acts on such pairs by $\{x,y\}\rt g=\{x\rt g,\,y\rt g\}$. Let $\Gamma_E$ be the graph with vertex set $X$ whose edges are the pairs in the orbit $E\rt G$, and let
\[
A(\Gamma_E)=\bigl\langle X\bigm| [x,y]\ \ (\{x,y\}\in E\rt G)\bigr\rangle
\]
be the corresponding right-angled Artin group.

\begin{lemma}\label{lem:commword}
Let $x,y\in X$, $g\in G$, and put $g_3=\theta_y^{-1}(g)$, $g_2=\theta_x^{-1}(g_3)$, $g_1=\theta_y(g_2)$. Then $\theta_{[x,y]}=\theta_x\theta_y\theta_x^{-1}\theta_y^{-1}$ and
\[
[x,y]\rt g=(x\rt g_1)\,(y\rt g_2)\,(x\rt g_2)^{-1}\,(y\rt g_3)^{-1}.
\]
\end{lemma}

\begin{proof}
Since $w\mapsto\theta_w$ is a homomorphism $F(X)\to\mathrm{Sym}(G)$, $\theta_{[x,y]}=\theta_x\theta_y\theta_x^{-1}\theta_y^{-1}$; note that this concerns composition of the maps $\theta_x$, not their values on products in $G$. For the second statement apply \eqref{eq:wordaction} to the word $z_1z_2z_3z_4=x\,y\,x^{-1}y^{-1}$. The elements attached to the letters are
\[
g_4=g,\qquad g_3=\theta_{y^{-1}}(g)=\theta_y^{-1}(g),\qquad g_2=\theta_{x^{-1}y^{-1}}(g)=\theta_x^{-1}(g_3),\qquad g_1=\theta_{yx^{-1}y^{-1}}(g)=\theta_y(g_2),
\]
which are the elements in the statement. The four letters of $[x,y]\rt g$ are $z_1\rt g_1=x\rt g_1$, $z_2\rt g_2=y\rt g_2$, and, by \eqref{eq:inv},
\[
z_3\rt g_3=x^{-1}\rt g_3=\bigl(x\rt\theta_x^{-1}(g_3)\bigr)^{-1}=(x\rt g_2)^{-1},\qquad
z_4\rt g_4=y^{-1}\rt g=\bigl(y\rt\theta_y^{-1}(g)\bigr)^{-1}=(y\rt g_3)^{-1}.
\]
\end{proof}

\begin{theorem}\label{thm:comm}
The following are equivalent:
\begin{enumerate}
\item[(i)] for every $\{x,y\}\in E$, with $x=x_{Ha}$ and $y=x_{Hb}$:
\begin{enumerate}
\item[(a)] $\theta_x\theta_y=\theta_y\theta_x$;
\item[(b)] $\theta_y(u)u^{-1}\in a^{-1}Ha$ and $\theta_x(u)u^{-1}\in b^{-1}Hb$ for all $u\in G$;
\end{enumerate}
\item[(ii)] $G$ embeds in $M_{R_E}$, $\bar G\cap\bar K=1$, and $\bar K$ is presented by the commutators $[x,y]$, $\{x,y\}\in E\rt G$.
\end{enumerate}
In this case
\[
M_{R_E}\cong G\bowtiel A(\Gamma_E).
\]
\end{theorem}

\begin{proof}
We first reformulate (b). For $x=x_{Ha}$ and $u\in G$,
\[
\theta_y(u)u^{-1}\in a^{-1}Ha\iff a\,\theta_y(u)\,u^{-1}a^{-1}\in H\iff Ha\,\theta_y(u)=Hau\iff x\rt\theta_y(u)=x\rt u .
\]
So (b) says that $x\rt\theta_y(u)=x\rt u$ and $y\rt\theta_x(u)=y\rt u$ for all $u\in G$.

(i)$\Rightarrow$(ii). Let $\{x,y\}\in E$. By (a) and Lemma~\ref{lem:commword}, $\theta_{[x,y]}=\theta_x\theta_y\theta_x^{-1}\theta_y^{-1}=\mathrm{id}$. So Theorem~\ref{thm:trivialaction} applies to $R_E$: $G$ embeds, $\bar G\cap\bar K=1$, and $\bar K\cong F(X)/\ncl{R_E\rt G}$. We compute $R_E\rt G$. Let $g\in G$ and let $g_1,g_2,g_3$ be as in Lemma~\ref{lem:commword}; recall $g_1=\theta_y(g_2)$ and $g_3=\theta_x(g_2)$. By (b),
\[
x\rt g_1=x\rt\theta_y(g_2)=x\rt g_2,\qquad y\rt g_3=y\rt\theta_x(g_2)=y\rt g_2 ,
\]
so Lemma~\ref{lem:commword} gives
\[
[x,y]\rt g=(x\rt g_2)(y\rt g_2)(x\rt g_2)^{-1}(y\rt g_2)^{-1}=\bigl[x\rt g_2,\ y\rt g_2\bigr].
\]
Since $g_2=\theta_x^{-1}\theta_y^{-1}(g)$ and the output maps are bijections, $g_2$ runs through $G$ as $g$ does. Hence $R_E\rt G$ is the set of commutators $[x\rt u,\,y\rt u]$, $\{x,y\}\in E$, $u\in G$, that is, the commutators along the pairs in $E\rt G$. Therefore $\bar K\cong A(\Gamma_E)$, and $M_{R_E}\cong G\bowtiel A(\Gamma_E)$.

(ii)$\Rightarrow$(i). Assumption (ii) contains condition (ii) of Theorem~\ref{thm:trivialaction}, so that theorem gives $\theta_{[x,y]}=\mathrm{id}$ for $\{x,y\}\in E$, that is, $\theta_x\theta_y\theta_x^{-1}\theta_y^{-1}=\mathrm{id}$; this is (a). For (b), let $\{x,y\}\in E$ and $g\in G$. As in the proof of Theorem~\ref{thm:trivialaction}, $\theta_{[x,y]}=\mathrm{id}$ gives $[x,y]\rt g=g^{-1}[x,y]\,g$ in $M$, and this is trivial in $M_{R_E}$. So the word $[x,y]\rt g$ is trivial in $\bar K$, which by (ii) is $A(\Gamma_E)$. The abelianization of $A(\Gamma_E)$ is the free abelian group with basis $\{\delta_z:z\in X\}$, since all defining relators are commutators. By Lemma~\ref{lem:commword}, the image of $[x,y]\rt g$ in it is
\[
\delta_p+\delta_q-\delta_r-\delta_s,\qquad p=x\rt g_1,\ q=y\rt g_2,\ r=x\rt g_2,\ s=y\rt g_3 .
\]
This vanishes only if $\{p,q\}=\{r,s\}$ as multisets. If $q=r$, then $Hbg_2=Hag_2$, so $Ha=Hb$ and $x=y$, which is excluded. Hence $p=r$ and $q=s$, that is,
\[
x\rt\theta_y(g_2)=x\rt g_2,\qquad y\rt\theta_x(g_2)=y\rt g_2 .
\]
Since $g_2$ runs through $G$, this is (b) in the reformulated form.
\end{proof}

Thus a commutation relation between two states forces commutation along its whole orbit: one cannot prescribe that only $x_{Ha}$ and $x_{Hb}$ commute. If all states commute, $\Gamma_E$ is the complete graph and $A(\Gamma_E)\cong\mathbb Z^m$.

\begin{corollary}\label{cor:abelian}
Let $m=[G:H]\ge2$ and let $R$ consist of all commutators $[x,y]$, $x,y\in X$. Then $G$ embeds and $M_R\cong G\bowtiel\mathbb Z^m$ via the natural maps if and only if the output maps commute pairwise and
\[
\theta_{x_{Ha}}(u)\,u^{-1}\in\bigcap_{Hb\ne Ha}b^{-1}Hb\qquad(a,u\in G).
\]
If $H$ is normal, the second condition says exactly that $\kappa(g)\in Hg$ for all $g$. Finally, if $H$ is normal, the output maps commute pairwise, $\kappa(g)\in Hg$ for all $g$ and $\kappa^n=\mathrm{id}$, then adding all commutators and all relations $x^n=1$ gives a group isomorphic to
\[
G\bowtiel(C_n)^m ,
\]
a group of order $n^m|G|$ when $G$ is finite.
\end{corollary}

\begin{proof}
Let $E$ be the set of all pairs of distinct states; it is non-empty because $m\ge2$, and $E\rt G=E$. Then $\Gamma_E$ is the complete graph on $X$, and $A(\Gamma_E)=\mathbb Z^m$. So Theorem~\ref{thm:comm} gives the first statement, with condition (i)(b) of Theorem~\ref{thm:comm} taken for all pairs. Fix a state $x_{Ha}$. It belongs to the pairs $\{x_{Ha},x_{Hb}\}$ with $Hb\ne Ha$, and for each of them (b) requires $\theta_{x_{Ha}}(u)u^{-1}\in b^{-1}Hb$; note that $b^{-1}Hb$ depends only on the coset $Hb$, since $(hb)^{-1}H(hb)=b^{-1}Hb$ for $h\in H$. Taking all these pairs together gives the displayed condition.

If $H$ is normal, then $b^{-1}Hb=H$ for every $b$, and the condition reads $\theta_{x_{Ha}}(u)u^{-1}\in H$ for all $a,u$. For $a=1$ this is $\kappa(u)\in Hu$. Conversely, if $\kappa(g)\in Hg$ for all $g$, then Lemma~\ref{lem:cosetpres}(b) gives $Ha\,\theta_{x_{Ha}}(u)=Hau$, that is, $\theta_{x_{Ha}}(u)u^{-1}\in a^{-1}Ha=H$.

For the last statement, let $R$ consist of all commutators and all powers $x^n$. The commutators act trivially on $G$ because the output maps commute, and the powers act trivially because $\theta_x^n=\mathrm{id}$ by $\kappa^n=\mathrm{id}$ and Lemma~\ref{lem:cosetpres}. So Theorem~\ref{thm:trivialaction} applies to $R$, and the right factor is $F(X)/\ncl{R\rt G}$. By the proof of Theorem~\ref{thm:main}, $x^n\rt g=(x\rt g)^n$, so the powers give the powers $y^n$ of all states; by the proof of Theorem~\ref{thm:comm}, the commutators give all commutators. Hence the right factor is $F(X)$ modulo all commutators and all $n$-th powers of the generators, which is $(\mathbb Z/n)^m=(C_n)^m$. Its order is $n^m$, so the product has order $n^m|G|$ when $G$ is finite.
\end{proof}

\begin{example}\label{ex:Z6comm}
In Example~\ref{ex:Z6} the subgroup $H=\{0,3\}$ is normal, $\kappa$ preserves the cosets, and the output maps $(2\,5)$, $(1\,4)$, $(1\,4)(2\,5)$ commute pairwise. Recall from Example~\ref{ex:Z6} that, with $\mathbb Z_6=\langle u\mid u^6\rangle$, the group $M$ is defined by the relations
\[
\mathcal Q:\qquad u^6,\qquad x_0u=u\,x_1,\qquad x_1u=u^4x_2,\qquad x_2u=u^4x_0 .
\]
By Corollary~\ref{cor:abelian},
\[
\bigl\langle u,x_0,x_1,x_2\bigm|\mathcal Q,\ [x_0,x_1],\ [x_0,x_2],\ [x_1,x_2]\bigr\rangle\cong\mathbb Z_6\bowtiel\mathbb Z^3
\]
and
\[
\bigl\langle u,x_0,x_1,x_2\bigm|\mathcal Q,\ [x_0,x_1],\ [x_0,x_2],\ [x_1,x_2],\ x_0^2,\ x_1^2,\ x_2^2\bigr\rangle\cong\mathbb Z_6\bowtiel(C_2)^3 ,
\]
the latter of order $48$ (confirmed by Todd--Coxeter enumeration), and in both groups no output map is a homomorphism.
\end{example}

\begin{remark}\label{rem:commdata}
We checked the conditions of Corollary~\ref{cor:abelian} for all families on $\mathbb Z_4$, $\mathbb Z_6$, $\mathbb Z_8$, $\mathbb Z_9$, $S_3$, $D_4$, $A_4$, $\mathbb Z_2\times\mathbb Z_4$, $\mathbb Z_2^3$, $\mathbb Z_3^2$, $D_6$, $\mathrm{Dic}_3$, $Q_8$ and, up to $2\cdot10^4$ families per pair $(G,H)$, on $S_4$, $D_8$ and $\mathbb Z_2\times D_4$. Every family satisfying them preserves the cosets. They hold for many families with non-trivial outputs and $H$ not normal, for instance for $93$ families on $(S_4,D_4)$ and $21$ on $(D_6,C_2\times C_2)$; for all of these, $\theta_x(u)u^{-1}$ lies in $\core_G(H)$, so Theorem~\ref{thm:abelian} below applies. When the outputs are trivial, $M_R\cong\mathbb Z^m\rtimes G$ with $G$ permuting the coordinates.
\end{remark}

\subsection{Abelian right factors}\label{subsec:abelian}

In this subsection we combine three kinds of relations among the states: the commutators $[x,y]$, which make the right factor abelian; the powers $x^n$, which make it finite of exponent dividing $n$; and linear relations, which cut it down further. In this way we obtain prescribed finite abelian right factors. We first fix the notation.

\emph{The group $(\mathbb Z/n)^X$.} We write $(\mathbb Z/n)^X$ for the set of all vectors $e=(e_x)_{x\in X}$ with one coordinate $e_x\in\mathbb Z/n$ for each state; with coordinatewise addition it is the direct product of $|X|=[G:H]$ copies of $\mathbb Z/n$. For a state $x$ let $\delta_x$ be the vector with entry $1$ at $x$ and $0$ elsewhere. If all states commute and have order dividing $n$, the right factor becomes $F(X)/\ncl{[x,y],\,x^n}$, which is isomorphic to $(\mathbb Z/n)^X$ via $x\mapsto\delta_x$; a word in the states is then sent to the vector that counts, modulo $n$, how often each state occurs in it.

\emph{Linear relations.} For $e\in(\mathbb Z/n)^X$ fix representatives $0\le e_x<n$ and put
\[
r_e=\prod_{x\in X}x^{e_x}\qquad\text{(in a fixed order of $X$)},
\]
a word whose image in $(\mathbb Z/n)^X$ is $e$. For instance, if $X=\{x_0,x_1,x_2\}$ and $e=(1,1,1)$, then $r_e=x_0x_1x_2$. Adding the relation $r_e=1$ means that the vector $e$ becomes $0$; for a subgroup $V$ of $(\mathbb Z/n)^X$ the relations $r_e=1$, $e\in V$, therefore replace $(\mathbb Z/n)^X$ by $(\mathbb Z/n)^X/V$, if nothing else happens.

\emph{The action of $G$.} The group $G$ permutes the states, $x\mapsto x\rt g$, and hence permutes the coordinates of $(\mathbb Z/n)^X$: we put $(e\cdot g)_{x\rt g}=e_x$, so that the entry of $e$ at $x$ is moved to the coordinate $x\rt g$; in particular $\delta_x\cdot g=\delta_{x\rt g}$. With this action $(\mathbb Z/n)^X$ is the permutation module $(\mathbb Z/n)[H\backslash G]$. A subgroup of $(\mathbb Z/n)^X$ that is mapped into itself by all $g\in G$ is called a \emph{$G$-submodule}, and for a subgroup $V$ we write $\bar V$ for the smallest $G$-submodule containing $V$; it is the subgroup generated by all vectors $e\cdot g$ with $e\in V$ and $g\in G$. As for the power relations, a linear relation is propagated by the action of $G$, so adding the relations $r_e=1$, $e\in V$, in fact kills $\bar V$.

\emph{The core of $H$.} Finally, let
\[
C=\core_G(H)=\bigcap_{g\in G}g^{-1}Hg ,
\]
the largest normal subgroup of $G$ contained in $H$. Condition (H1) below says that each output map changes every element only by an element of $C$. Since $C$ is normal and contained in $H$, such a change does not move any coset $Ha$, whatever $a$ is; this is what makes $G$ act on words in the states letter by letter (Step~1 of the proof).

\begin{theorem}\label{thm:abelian}
Assume that
\begin{enumerate}
\item[(H1)] $\theta_x(u)\,u^{-1}\in C$ for all $x\in X$ and $u\in G$;
\item[(H2)] the output maps commute pairwise;
\item[(H3)] $\theta_x^n=\mathrm{id}$ for all $x\in X$.
\end{enumerate}
Let $V\le(\mathbb Z/n)^X$ be a subgroup such that $\prod_x\theta_x^{e_x}=\mathrm{id}$ for every $e\in V$, and let $\bar V$ be the $G$-submodule generated by $V$. Let $R$ consist of all commutators $[x,y]$, all powers $x^n$ and the words $r_e$, $e\in V$. Then $G$ embeds in $M_R$, meets the image of $F(X)$ trivially, and
\[
M_R\cong G\bowtiel\bigl((\mathbb Z/n)^X/\bar V\bigr).
\]
\end{theorem}

\begin{proof}
\emph{Step 1: $G$ acts on words letter by letter.} We claim that for every word $w$ over $X\cup X^{-1}$ and every $g\in G$, the word $w\rt g$ is obtained from $w$ by replacing each letter $x^{\pm1}$ by $(x\rt g)^{\pm1}$.

First, $\theta_x(u)\in Cu$ for all $x\in X$ and $u\in G$, by (H1). Also $\theta_x^{-1}(u)\in Cu$: put $v=\theta_x^{-1}(u)$; then $u\,v^{-1}=\theta_x(v)v^{-1}\in C$, so $v\in Cu$. Since $C$ is normal, $\theta_x^{\pm1}(cu)\in C\,cu=Cu$ for $c\in C$; so the maps $\theta_x^{\pm1}$ preserve every coset $Cu$. By \eqref{eq:wordaction}, the $i$-th letter of $w\rt g$ is $z_i\rt g_i$, where $g_i=\theta_{z_{i+1}\cdots z_k}(g)$ is obtained from $g$ by applying maps $\theta_x^{\pm1}$; hence $g_i\in Cg$. Write $g_i=cg$ with $c\in C$. For a state $x=x_{Ha}$ we have $aca^{-1}\in C\subseteq H$, because $C$ is normal and contained in $H$, so $Hag_i=H(aca^{-1})ag=Hag$, that is, $x\rt g_i=x\rt g$. For an inverse letter, \eqref{eq:inv} gives $x^{-1}\rt g_i=\bigl(x\rt\theta_x^{-1}(g_i)\bigr)^{-1}=(x\rt g)^{-1}$, since $\theta_x^{-1}(g_i)\in Cg$ as well. This proves the claim.

\emph{Step 2: the relators act trivially on $G$.} For a commutator, $\theta_{[x,y]}=\theta_x\theta_y\theta_x^{-1}\theta_y^{-1}=\mathrm{id}$ by (H2). For a power, $\theta_{x^n}=\theta_x^n=\mathrm{id}$ by (H3). For $r_e$, $\theta_{r_e}$ is the product of the maps $\theta_x^{e_x}$ in the fixed order of $X$, which by (H2) equals $\prod_x\theta_x^{e_x}$ in any order, and this is the identity by the choice of $V$.

\emph{Step 3: the right factor.} By Step 2 and Theorem~\ref{thm:trivialaction}, $G$ embeds in $M_R$, $\bar G\cap\bar K=1$, and $M_R\cong G\bowtiel F(X)/\ncl{R\rt G}$. By Step 1, $R\rt G$ consists of the commutators $[x\rt g,y\rt g]$, which are again all commutators, the powers $(x\rt g)^n$, which are all $n$-th powers of states, and the words obtained from $r_e$ by replacing each $x$ by $x\rt g$. The quotient of $F(X)$ by all commutators and all $n$-th powers of states is $(\mathbb Z/n)^X$, the state $x$ becoming the vector $\delta_x$. In it, the word obtained from $r_e$ becomes the vector with entry $e_x$ at the coordinate $x\rt g$, which is $e\cdot g$. So the remaining relators generate the subgroup spanned by all $e\cdot g$ with $e\in V$ and $g\in G$, which is the $G$-submodule $\bar V$ generated by $V$. Hence the right factor is $(\mathbb Z/n)^X/\bar V$.
\end{proof}

Condition (H1) of Theorem~\ref{thm:abelian} implies that $\kappa$ preserves the cosets of $H$ and that the second condition of Corollary~\ref{cor:abelian} holds; if $H$ is normal, (H1) is just $\kappa(g)\in Hg$, but (H1) also holds for many families with $H$ not normal (Remark~\ref{rem:commdata}). Thus the abelian right factors produced in this way are the quotients of the permutation module $(\mathbb Z/n)[H\backslash G]$ by submodules generated by vectors satisfying the condition $\prod_x\theta_x^{e_x}=\mathrm{id}$. Every homocyclic group of rank at least $2$ arises, and except for $(C_2)^2$ it arises with non-automorphic outputs.

\begin{proposition}\label{prop:homocyclic}
Let $n,k\ge2$, $G=\mathbb Z_{nk}$ and $H=k\mathbb Z_{nk}$, so that $|H|=n$ and $[G:H]=k$. For $c_1,\dots,c_{k-1}\in H$ and $c_0=0$, put $c(g)=c_{g\bmod k}$ and $\kappa(g)=g+c(g)$. Then $\kappa$ defines an admissible family satisfying conditions (H1)--(H3) of Theorem~\ref{thm:abelian}, and adding all commutators and $n$-th powers gives a group isomorphic to
\[
\mathbb Z_{nk}\bowtiel(C_n)^k .
\]
The output maps are $\theta_{x_a}(u)=u+c(a+u)-c(a)$. If $c_t\ne t\,c_1$ for some $t$, or $k\,c_1\ne0$ in $\mathbb Z_{nk}$, then $\kappa$ is not a homomorphism, and no output map is a homomorphism; such choices exist unless $(n,k)=(2,2)$.
\end{proposition}

\begin{proof}
Since $|G|=nk$ and $H=k\mathbb Z_{nk}$, we have $|H|=n$ and $[G:H]=k$; the cosets of $H$ are the residue classes modulo $k$, so $c(g)$ depends only on the coset of $g$, and $c(g)\in H$.

\emph{Admissibility.} For $h\in H$ and $g\in G$ we have $c(h+g)=c(g)$, so $\kappa(h+g)=h+g+c(g)=h+\kappa(g)$. This is \eqref{eq:kappa} with $\rho=\mathrm{id}$, so $\kappa$ defines an admissible family, with output maps
\[
\theta_{x_a}(u)=\kappa(a+u)-\kappa(a)=u+c(a+u)-c(a).
\]
\emph{(H1).} As $G$ is abelian, $C=\core_G(H)=H$, and $\theta_{x_a}(u)-u=c(a+u)-c(a)\in H$.

\emph{(H2).} Let $u'=\theta_{x_b}(u)=u+c(b+u)-c(b)$. Since $u'-u\in H$, we have $c(a+u')=c(a+u)$, so
\[
\theta_{x_a}\theta_{x_b}(u)=u'+c(a+u)-c(a)=u+c(b+u)-c(b)+c(a+u)-c(a),
\]
which is symmetric in $a$ and $b$. So the output maps commute.

\emph{(H3).} The same argument shows by induction that $\theta_{x_a}^{\,j}(u)=u+j\bigl(c(a+u)-c(a)\bigr)$. For $j=n$ this is $u$, because $c(a+u)-c(a)\in H$ and $|H|=n$.

Theorem~\ref{thm:abelian} with $V=0$ now shows that the resulting group is isomorphic to $\mathbb Z_{nk}\bowtiel(\mathbb Z/n)^k=\mathbb Z_{nk}\bowtiel(C_n)^k$.

\emph{When $\kappa$ is a homomorphism.} Suppose that $\kappa$ is a homomorphism. Then for $0\le t<k$ we have $t+c_t=\kappa(t)=t\,\kappa(1)=t+t\,c_1$, so $c_t=t\,c_1$. Moreover $\kappa(k)=k+c_0=k$, since $k\in H$, while $\kappa(k)=k\,\kappa(1)=k+k\,c_1$; so $k\,c_1=0$. Hence, if $c_t\ne tc_1$ for some $t$ or $kc_1\ne0$, then $\kappa$ is not a homomorphism, and by \cite[Corollary~2.14]{A} no output map is a homomorphism. Such choices exist unless $(n,k)=(2,2)$: for $k\ge3$ take $c_1=0$ and $c_2=k$, which is non-zero since $n\ge2$; for $k=2$ and $n\ge3$ take $c_1=2\in H$, so that $2c_1=4\ne0$ in $\mathbb Z_{2n}$. For $(n,k)=(2,2)$ we have $G=\mathbb Z_4$, $H=\{0,2\}$ and $c_1\in\{0,2\}$; then $\kappa$ is the identity or multiplication by $3$, both automorphisms.
\end{proof}

\begin{corollary}\label{cor:elemab}
For every prime $p$ and every $k\ge2$, the elementary abelian group $(C_p)^k$ occurs as the right factor of a Zappa--Sz\'ep product $\mathbb Z_{pk}\bowtiel(C_p)^k$ obtained from a coset family by adding power and commutation relations; except for $p=k=2$, the family can be chosen with no output map a homomorphism.
\end{corollary}

\begin{proof}
Apply Proposition~\ref{prop:homocyclic} with $n=p$: it gives $\mathbb Z_{pk}\bowtiel(C_p)^k$, and a family with no homomorphic output map unless $(p,k)=(2,2)$.
\end{proof}

\begin{example}\label{ex:Z6V}
In Example~\ref{ex:Z6comm} the outputs satisfy $\theta_{x_0}\theta_{x_1}\theta_{x_2}=\bigl((1\,4)(2\,5)\bigr)^2=\mathrm{id}$. Taking $V=\langle(1,1,1)\rangle$, which is $G$-invariant, Theorem~\ref{thm:abelian} gives
\[
\bigl\langle u,x_0,x_1,x_2\bigm|\mathcal Q,\ [x_0,x_1],\ [x_0,x_2],\ [x_1,x_2],\ x_0^2,\ x_1^2,\ x_2^2,\ x_0x_1x_2\bigr\rangle\cong\mathbb Z_6\bowtiel(C_2)^2 ,
\]
of order $24$. On the other hand, the relation $x_0=x_1$ violates the condition, since $\theta_{x_0}\ne\theta_{x_1}$: in the resulting group, of order $12$, the element $3\in\mathbb Z_6$ lies in the image of $F(X)$. Both orders were confirmed by Todd--Coxeter enumeration.
\end{example}

%=====================================================================
\section{Further directions}\label{sec:further}
%=====================================================================

Theorems~\ref{thmA} and~\ref{thmB} determine the group in the case $\kappa(g)\in Hg$ completely. Two questions remain open outside this case.

\begin{problem}\label{prob:general}
\leavevmode
\begin{enumerate}
\item[(a)] When $\theta_x^n=\mathrm{id}$ for all states and $n\ge 3$, give a criterion for the finiteness of $K_n$, that is, of the group $W$ of Proposition~\ref{prop:polygon}. Is $K_n$ infinite for constant families whenever $n$ differs from the order of $\psi$? By Example~\ref{ex:D14}, for $n=3$ the curvature of the triangle of groups underlying~\eqref{eq:polygon} does not decide the question. On the other hand, $K_3$ has a presentation whose relators are the cubes $x^3$ and positive words of length $3$ (Corollary~\ref{cor:Kn}). Can the finiteness of $K_3$ be read off from this triangular presentation?
\item[(b)] When $\kappa$ does not preserve the cosets and some $\theta_x^n\ne\mathrm{id}$, determine the kernel of $G\to M_n$. It lies in $\core_G(S)$ and may be trivial even when $S\ne1$ (Example~\ref{ex:Z8n2}). The relators $(t\kappa(t)^{-1}y)^n$ of \eqref{eq:hnnpower} no longer lie in $\langle H,y\rangle$, so the amalgam argument of Theorem~\ref{thm:cp} does not apply. The smallest case we could not decide is $G=\mathbb Z_9$, $H=3\mathbb Z_9$, $n=3$: for $18$ families, permutation representations of $M_3$ show only that the kernel lies in $H$.
\end{enumerate}
\end{problem}

\begin{problem}\label{prob:SN}
In the situation of Theorem~\ref{thm:cp}, characterize the families for which $\theta_x(N)\subseteq N$ for all states, that is, for which $G/N$ meets the image of the original free factor trivially (Remark~\ref{rem:SN}).
\end{problem}

\begin{problem}\label{prob:comm}
Is every family satisfying the conditions of Corollary~\ref{cor:abelian} coset-preserving (Remark~\ref{rem:commdata})? Equivalently, do these conditions imply (H1) of Theorem~\ref{thm:abelian}?
\end{problem}

\medskip\noindent\textbf{The conjugacy problem.} For finite $G$ the groups of Theorems~\ref{thmA} and~\ref{thmB} are fundamental groups of finite graphs of finite groups (Proposition~\ref{prop:hnn} and the proof of Theorem~\ref{thm:cp}), hence virtually free, and their conjugacy problem is decidable. For infinite $G$ we do not know a general answer, and Proposition~\ref{prop:hnn} connects the question with recent work. By \cite[Theorem~2.11]{A}, for a bijective family $\rho$ is an isomorphism between the subgroups $H$ and $\rho(H)$ of the same finite index $m$, so $M$ is the HNN extension of $G$ along such an isomorphism. For $m=1$, $\rho$ is an automorphism and $M=G\rtimes_\rho\mathbb Z$; when $G$ is a finitely generated free group this is a free-by-cyclic group, whose conjugacy problem is decidable \cite{BMMV}. If the bijectivity of $\kappa$ is dropped, $m=1$ allows injective non-surjective $\rho$, and $M$ becomes an ascending HNN extension, whose conjugacy problem was recently solved for finitely generated free $G$ by Logan \cite{Lo}. For $G=\mathbb Z$ and $m>1$ one obtains the Baumslag--Solitar groups $BS(m,\pm m)$. The finiteness of the index matters: there are HNN extensions of finitely generated free groups, with finitely generated associated subgroups, whose conjugacy problem is undecidable \cite{Mi}. For a free group $G$ and $H=\rho(H)$ normal of finite index, Shen and Ushakov \cite{SU} recently showed that the word problem is decidable in polynomial time; the conjugacy problem in this class is not covered by their results.

\begin{problem}\label{prob:conj}
Let $G$ be a finitely generated free group and $\rho\colon H\to\rho(H)$ an isomorphism between subgroups of the same finite index $m>1$. Is the conjugacy problem decidable for the HNN extension $G\ast_\rho$, that is, for the Zappa--Sz\'ep products $G\bowtiel F(X)$ of \cite{A} with $G$ free? What about the quotients $M_R$ studied in this paper?
\end{problem}

Proposition~\ref{prop:descent} and Theorem~\ref{thm:trivialaction} apply to any set of relators. For relators such as $x_{Ha}x_{Hb}=x_{Hc}$, or for mixtures of powers and commutations along an arbitrary graph, they reduce the question to conditions on $\kappa$ of the kind found in Theorems~\ref{thm:main} and~\ref{thm:comm}; for graph products of cyclic groups, combining both theorems is straightforward.

Finally, Agore and N\u{a}st\u{a}sescu \cite{AN} study the Hopf algebras that factorize through a Taft algebra and a group algebra. It would be interesting to apply their results to the group algebras of the groups $M_n$ obtained here.

%=====================================================================
\section*{Acknowledgements}
The author thanks the late Professor Stephen J. Pride (University of Glasgow) for the discussions during his visits to T\"urkiye in 2012--2014, from which the ideas of this paper and of \cite{A} originated.

\section*{Declaration of Generative AI Use}
The author used the generative AI tool Claude (Anthropic; Claude Opus 5.5) for language editing, \LaTeX{} formatting, computer-assisted verification, and suggestions on certain statements and examples to improve the presentation and check computations. The author reviewed all statements and proofs and takes full responsibility for the content.

\end{document}